\documentclass[11pt,reqno]{amsart}
\usepackage{amsmath,amsfonts,amssymb,amsthm,mathtools}
\usepackage[numbers,sort&compress]{natbib}
\usepackage{mathrsfs}
\usepackage{microtype}
\usepackage{enumitem}
\usepackage[colorlinks=true]{hyperref}
\newtheorem{theorem}{Theorem}[section]
\newtheorem{lemma}[theorem]{Lemma}

\newtheorem{corollary}[theorem]{Corollary}

\theoremstyle{definition}
\newtheorem{definition}[theorem]{Definition}
\theoremstyle{remark}
\newtheorem{remark}[theorem]{Remark}
\numberwithin{equation}{section}

\newcommand{\R}{\mathbb{R}}
\newcommand{\T}{\mathcal{T}}
\newcommand{\E}{\mathcal{E}}
\newcommand{\Lop}{\mathcal{L}}
\newcommand{\1}{\mathbf{1}}

\begin{document}
\title{Sharp trackable spaces and profiles for exact output tracking of Grushin-type parabolic equations}
\author{\sffamily Yuanhang Liu$^{1, *}$ \\
{\sffamily\small $^1$ School of Mathematics and Statistics, Zhaoqing University, Guangdong 526061, China.}\\
}
\thanks{$ ^*$ Corresponding author: liuyuanhang97@163.com}
\keywords{Grushin operator; exact output tracking; degenerate parabolic equation; null controllability.}
\subjclass[2020]{35K65, 93B05, 93C20, 46E22}

\begin{abstract}
In this paper, we study exact output tracking for a Grushin-type parabolic equation on a rectangle, with strip control and trace output on the degeneracy line. The transverse Fourier decomposition, combined with Laplace transform and Hardy space arguments, reduces the problem to a family of one-dimensional operators with a spectral parameter. Uniform estimates for the modal Green kernels and a sharp two-variable weight yield a complete characterization of the exactly trackable outputs for all nonnegative degeneracy parameters. The same weight provides the unique minimum-norm control with two-sided cost bounds, sharp time radii, and the optimal transverse holomorphy strip for trackable outputs. It also characterizes the profiles attainable at a prescribed interior time. The trackable spaces increase strictly with the degeneracy parameter and two critical values appear, including one third, where the profile weight has a logarithmic correction, and the null-controllability threshold, where the minimal null control time equals the holomorphy half-width.
\end{abstract}
\maketitle
\raggedbottom
\pagestyle{myheadings}
\thispagestyle{plain}
\markboth{Exact output tracking for Grushin equations}{Y. Liu}

\section{Introduction}\label{sec:introduction}

\subsection{Research motivation}

Output tracking consists in choosing a control so that a measured quantity follows a prescribed signal during a time interval. This objective is weaker than full state tracking and is often the only meaningful one when only a boundary trace or a partial observation is available. In the finite dimensional linear setting the problem now has a functional analytic formulation. Exact tracking is equivalent to the surjectivity of the control to output map and is characterized by a dual observability inequality, the same structure yields a variational construction of minimum norm tracking controls, and a natural approximate version is available when exact realizability fails \cite{ZZ}. Systems with quadratic nonlinearities have been treated by convexification methods \cite{RT}. For partial differential equations the problem is much less developed. For the heat equation with boundary control, tracking controllability has been studied through duality, unique continuation, transmutation from the wave equation and flatness arguments \cite{BPZ}. A different line of research develops error feedback for asymptotic and practical tracking, where the objective is not the exact realization of a prescribed signal in open loop \cite{GW}. To the best of our knowledge, degenerate parabolic equations, and in particular the Grushin equation, have not been analyzed from the point of view of exact output tracking. The present work is motivated by this gap.

\subsection{Current state of the art and limitations}

For the heat equation the reachable space has been studied since the moment method of \cite{FR}. Sharp descriptions were later obtained in terms of spaces of holomorphic functions. The reachable space was compared with Hardy–Smirnov and Bergman spaces \cite{HKT}, characterized as a sum of two weighted Bergman spaces on sectors \cite{KNT}, and identified with the Bergman space of the square whose diagonal is the controlled interval \cite{HO}. Exact output tracking in one space dimension was recently characterized completely for the heat equation with Neumann boundary control and Dirichlet boundary output \cite{DL}. That analysis identifies the trackable traces as weighted Gevrey spaces of order two and relates them to the reachable space through a scalar transfer function. The sharp regularity of trackable targets in the multidimensional setting is left as an open problem in \cite{BPZ}. These results depend crucially on the nondegenerate diffusion and on the explicit Gaussian kernel, so they do not cover interior degeneracy.

For the Grushin equation on a rectangle with strip control the thresholds for null controllability are now well understood. Null controllability holds in any positive time for weak degeneracy, requires a positive minimal time in the transition regime and fails for strong degeneracy \cite{BCG}. Exact values of the minimal time in several relevant geometries were obtained by different methods in \cite{BMM,BDE,ABM}. General non rectangular control sets and general potentials were treated in \cite{DKR}. Non controllability on the whole plane was established with prolate spheroidal wave functions \cite{LIS25}. Quantitative cost estimates for weakly degenerate parabolic equations with boundary control were derived in \cite{CMV}. More recent contributions concern observability inequalities from measurable sets \cite{LWWZ24}, Carleman estimates for equations with one interior degeneracy point \cite{WHLY}, coupled systems with switching control \cite{LWWApp}, optimal actuator location \cite{LWWAct}, and observability for stochastic evolution equations \cite{LWWZ26}. These works address null or approximate controllability, observation, cost or optimization of controls. They do not describe the exact set of realizable outputs. Reachable spaces for one dimensional degenerate problems with boundary degeneracy have also been characterized \cite{LG20,BLG}, but those equations degenerate at a boundary point and the results do not concern the Grushin operator or an interior degeneracy line. Finally, non isotropic Gevrey hypoellipticity for Grushin operators has been studied in \cite{HHM}, which makes anisotropic Gevrey classes a natural framework in this context.

Three gaps remain in the literature. The exact output space generated by controls supported in a strip is not known for the Grushin equation. The sharp relations between time regularity, transverse holomorphy and the degeneracy parameter are missing. The set of profiles that can be prescribed at a single interior time has not been described. The methods used for the heat equation do not apply directly because the spectral transfer function is not scalar. For the Grushin equation the transverse Fourier decomposition produces a family of one dimensional problems with a spectral parameter, and the corresponding Green kernel estimates must be uniform in this parameter and valid for complex frequencies.

\subsection{Main contributions and comparison with existing work}

We consider the Grushin equation with a strip control and with the trace on the degeneracy line as output. The first main contribution is a complete spectral description of the exactly trackable outputs on a half line. The trackable space is identified with a weighted Hilbert space whose weight is the inverse norm of a Green kernel for a family of one dimensional Sturm–Liouville problems. The exponential part of the weight is generated by an Agmon type height. The weight admits a factorization into an algebraic factor and an exponential factor, which also gives an equivalent explicit condition for exact trackability in Theorem~\ref{thm:char}. The same analysis provides the unique control of minimum norm and two sided bounds for its norm, together with the attainability of the lower bound in Theorem~\ref{thm:char}. Compared with the one dimensional heat result \cite{DL}, the scalar transfer function is replaced by a two variable symbol, the transverse parameter is retained, and the analysis covers every nonnegative value of the degeneracy parameter. The proof combines sharp Green kernel estimates, Hardy space methods and the Paley–Wiener theorem \cite{PW,STW}. One of the main difficulties is that the modal Green kernels must be estimated uniformly in the transverse frequency and continued to the boundary of the right half plane, so that the Fourier inversion can be performed mode by mode without losing uniformity.

The second contribution is the sharp geometry of the trackable outputs. For every fraction of the exponential transverse decay we define a time radius and prove that the derivative estimates cannot be improved. The radius is strictly decreasing and its exact asymptotic behavior is computed near the endpoint where the full exponential decay is required in Theorem~\ref{thm:geom}. The asymptotics display three regimes and a logarithmic correction at the critical value one third of the degeneracy parameter. The same analysis shows that the optimal strip of holomorphy in the transverse variable has half width equal to the Agmon height and that this width is sharp as stated in Theorem~\ref{thm:geom}.

The third contribution concerns profiles at a prescribed interior time. For every nonnegative value of the degeneracy parameter the profiles that can occur at a fixed time are characterized by a weighted sequence space in Theorem~\ref{thm:profiles}. The exponential factor is the same as in the global description, while the polynomial factor changes at the critical value one third. The sufficiency part is constructive and produces outputs whose time support is contained in any prescribed interval containing the observation time. This point is relevant in the strong degeneracy regime, where null controllability fails, and it shows that a precise weighted class of profiles can still be realized.

Finally, we describe the monotonicity in the degeneracy parameter. The trackable spaces form a strictly increasing family with respect to inclusion and the strictness can be detected by profiles at any interior time as shown in Corollary~\ref{cor:strict-inclusion}. At \(\gamma=1\) the critical transverse holomorphy half-width in
Theorem~\ref{thm:geom} coincides with the minimal null control time in
Corollary~\ref{cor:time}. Moreover, Theorem~\ref{thm:profiles} implies
that \(\T_\gamma(T)\) contains a nonzero output for every \(T>0\), so
exact output tracking of nonzero outputs has no positive minimal time. This contrast between the two control notions is not present in the heat equation results. The present work is also different in nature from approximate tracking \cite{BPZ} and from practical feedback tracking \cite{GW}, since the output is prescribed exactly and the characterizing space is sharp.

\subsection{Organisation of the paper}

The paper is organised as follows. Section \ref{sec:setting} introduces the control system, the modal reduction, the two variable weight and the main results. Section \ref{sec:aux} contains the auxiliary estimates and the elementary lemmas. Section \ref{sec:proofs} contains the proofs of the main theorems. Appendix \ref{app:proofs} gathers the proofs of the technical Green kernel estimates.

\section{Setting and main results}\label{sec:setting}

\subsection{The control system and the output}\label{subsec:system}

Throughout the paper $\gamma\ge0$ denotes the degeneracy parameter, and
$a,b\in(0,1)$ with $a<b$ are fixed. We set $\Omega:=(-1,1)\times(0,1)$ and
$\omega:=(a,b)\times(0,1)$. For $\gamma=0$ we take $|x|^{2\gamma}=1$ everywhere.
The state, control and output are real valued. We use their complexifications
for Fourier and Laplace transforms.
Given a horizon $T\in(0,\infty]$ and a control
$u\in L^2((0,T)\times\omega)$ we consider the Grushin-type equation
\begin{equation}\label{eq:system}
\begin{cases}
\partial_t f-\partial_x^2f-|x|^{2\gamma}\partial_y^2f=\1_\omega u & \text{in }(0,T)\times\Omega,\\
f=0 & \text{on }(0,T)\times\partial\Omega,\\
f(0,\cdot)=0 & \text{in }\Omega,
\end{cases}
\end{equation}
where $\1_\omega$ is the characteristic function of $\omega$. The output
is the trace on the line $x=0$, which is the degeneracy line when
$\gamma>0$. For almost every $(t,y)\in(0,T)\times(0,1)$ we set
\begin{equation}\label{eq:output}
h(t,y):=f(t,0,y).
\end{equation}
The object of study is the following set of outputs. \smallskip

\begin{definition}\label{def:trackable}
An output $h\in L^2((0,T)\times(0,1))$ is exactly trackable if some
$u\in L^2((0,T)\times\omega)$ drives a solution of \eqref{eq:system}
satisfying \eqref{eq:output} almost everywhere. We denote the set of these
outputs by $\T_\gamma(T)$. For $T=\infty$ the equation is understood on
every finite time interval.
\end{definition}

\subsection{Modal reduction and the two-variable symbol}\label{subsec:modal}

Both domains are products with the same transverse interval $(0,1)$,
and the coefficients of \eqref{eq:system} are independent of $y$.
For $n\ge1$ put $e_n(z)=\sqrt2\sin(n\pi z)$. For a square integrable
function $g$ of $(t,x,y)$ write
$g_n(t,x)=\int_0^1 g(t,x,y)e_n(y)\,dy$, with the same convention when
$x$ is absent. Projection of \eqref{eq:system} gives the modal problems
\begin{equation}\label{eq:mode}
\partial_tf_n-\partial_x^2f_n+(n\pi)^2|x|^{2\gamma}f_n=\1_{(a,b)}u_n,\qquad
f_n(t,\pm1)=0,\qquad f_n(0,\cdot)=0,
\end{equation}
and the modes of the output satisfy $h_n(t)=f_n(t,0)$ for almost every
$t$. Each of them involves the
self-adjoint Sturm--Liouville operator
\begin{equation}\label{eq:operator}
\Lop_\tau:=-\partial_x^2+\tau^2|x|^{2\gamma},\qquad
D(\Lop_\tau)=H^2(-1,1)\cap H^1_0(-1,1),\quad\tau>0.
\end{equation}

The analysis of the tracking problem is organised around a two-variable
symbol which replaces the scalar transfer function of the one-dimensional heat
case studied in \cite{DL}. For $\alpha\in(0,1]$ the Agmon height associated with the potential
$x\mapsto x^{2\gamma}$ is
\begin{equation}\label{eq:height}
\Phi_\gamma(\alpha):=\int_0^{\alpha}r^\gamma dr=\frac{\alpha^{\gamma+1}}{\gamma+1}.
\end{equation}
Write $\mathbb C_+=\{s\in\mathbb C\mid\operatorname{Re}s>0\}$.
For $\tau>0$ and $s\in\overline{\mathbb C_+}$ let $\mathcal G_{s,\tau}$
be the Dirichlet Green kernel of $\Lop_\tau+s$ on $(-1,1)$. Set
\begin{equation}\label{eq:Nsym}
\mathcal N(\xi,\tau):=\big\|\mathcal G_{i\xi,\tau}(0,\cdot)\big\|_{L^2(a,b)}^{-1},
\qquad \xi\in\R,\ \tau>0.
\end{equation}
We suppress the dependence on $\gamma$ in $\mathcal G_{s,\tau}$ and
$\mathcal N$. For $\tau\ge\pi$ the exponential part of the weight
is determined by the symbol
\begin{equation}\label{eq:symbol}
\Lambda_\gamma(s,\tau):=\int_0^{a}\big(s+\tau^2x^{2\gamma}\big)^{1/2}dx,
\end{equation}
where the square root is the principal branch, and by the weight
\begin{equation}\label{eq:weight}
W_\gamma(\xi,\tau):=\exp\big(\operatorname{Re}\Lambda_\gamma(i\xi,\tau)\big).
\end{equation}
For $r\ge0$ and $\tau\ge\pi$ define the algebraic factor
\begin{equation}\label{eq:prefactor}
 P_\gamma(r,\tau)=(\tau^2+r)^{1/2}
                  \big(\tau^{2/(1+\gamma)}+r\big)^{1/4}.
\end{equation}
We write $\asymp$ for two-sided bounds between positive quantities
with constants depending only on $\gamma,a,b$ unless stated otherwise.
For $g\in L^2(0,\infty)$ let $\mathcal F g$ be the Fourier transform of
its zero extension, with kernel $e^{-it\xi}$ and inverse factor $1/(2\pi)$.
Its Laplace transform is
\[
\widehat g(s)=\int_0^\infty e^{-st}g(t)\,dt,\qquad s\in\mathbb C_+ .
\]
We write $\widehat g(i\cdot)=\mathcal F g$ for the $L^2$ limit of
$\widehat g(\sigma+i\cdot)$ as $\sigma\downarrow0$. The same conventions
apply to Hilbert space valued functions. We also denote by
$C^\infty_{(0)}((0,\infty)\times(0,1))$ the space of restrictions to
$(0,\infty)\times(0,1)$ of functions in
$C^\infty([0,\infty)\times(0,1))$ whose partial derivatives of every order
vanish at $t=0$. Similarly, $C^\infty_{(0)}[0,\infty)$ denotes the space of
functions on $[0,\infty)$ of class $C^\infty$ whose derivatives of every order
vanish at $t=0$. We set
\begin{equation}\label{eq:class}
\begin{split}
\E_\gamma=\Big\{h&\in L^2((0,\infty)\times(0,1))\cap
 C^\infty_{(0)}((0,\infty)\times(0,1))\ \Big|\ \sum_{n\ge1}\int_\R|\mathcal F h_n(\xi)|^2
\mathcal N(\xi,n\pi)^2\,d\xi<\infty\Big\}.
\end{split}
\end{equation}
The space $\E_\gamma$ is endowed with the norm
\[
\|h\|^2_{\E_\gamma}
=\sum_{n\ge1}\int_\R|\mathcal F h_n(\xi)|^2\mathcal N(\xi,n\pi)^2\,d\xi .
\]

\subsection{Main results on exact tracking}\label{subsec:results}

The tracking problem has two natural formulations. The first is global in
time and asks which outputs can be realized on an entire interval. The
second is local in time and asks which profiles can occur at a prescribed
interior time. The results below show that both questions are governed by
the same spectral weight. We begin with the global formulation, for which
the exact output space and the minimum control cost can be described.

\begin{theorem}[Exact tracking and control cost]\label{thm:char}
Let $\gamma\ge0$.

$(1)$ \label{itm:half-line} On the half line $\T_\gamma(\infty)=\E_\gamma$.
Equivalently, $h\in L^2((0,\infty)\times(0,1))$ is exactly trackable
if and only if
\begin{equation}\label{eq:explicit-class}
 \sum_{n\ge1}\int_\R
 |\mathcal F h_n(\xi)|^2 P_\gamma(|\xi|,n\pi)^2
 W_\gamma(\xi,n\pi)^2\,d\xi<\infty .
\end{equation}

$(2)$ \label{cor:cost} For each $h\in\T_\gamma(\infty)$ there is a unique
control $u_h$ of minimum $L^2$ norm producing $h$. It satisfies
\begin{equation}\label{eq:cost}
 \frac{1}{2\pi}\|h\|_{\E_\gamma}^2
 \le \|u_h\|_{L^2((0,\infty)\times\omega)}^2
 \le \frac{3}{2\pi}\|h\|_{\E_\gamma}^2 .
\end{equation}
The lower bound is attained for some nonzero $h$.

$(3)$ \label{thm:finite} For every $0<T<\infty$,
\[
 \T_\gamma(T)=\big\{h|_{(0,T)}\ \big|\ h\in\E_\gamma\big\}.
\]
\end{theorem}

The weight in \eqref{eq:explicit-class} encodes two different properties
of the output. It controls the growth of the time derivatives of the modes
and also the holomorphic extension of the profile in the transverse
variable. We first quantify the time regularity. Set
$\rho_\gamma=\Phi_\gamma(a)$. At zero time frequency
$W_\gamma(0,n\pi)=e^{n\pi\rho_\gamma}$. Let $0\le\delta<1$ denote the
fraction of this exponential rate retained in the bound for each time
derivative. For the decay factor $e^{-\delta n\pi\rho_\gamma}$ define the
time radius by
\begin{equation}\label{eq:time-radius}
R_\gamma(\delta)=\inf_{v\ge0}
\left(\int_0^a\operatorname{Re}\sqrt{i+v^2x^{2\gamma}}\,dx
      -\delta v\rho_\gamma\right).
\end{equation}
The radius is defined variationally. Its behaviour near the endpoint
$\delta\uparrow1$ is explicit. To state the leading coefficient, put
$\Psi(z)=\operatorname{Re}\sqrt{z^2+i}-z$ for $z\ge0$ and define
\begin{equation}\label{eq:radius-constant}
 \kappa_\gamma=
 \begin{cases}
  \displaystyle\left(\frac{32}{27(1-3\gamma)(1+\gamma)^3}\right)^{1/4},
      &0\le\gamma<1/3,\\[6pt]
  (3/8)^{1/4}, &\gamma=1/3,\\[3pt]
  \displaystyle\left(\frac{1+\gamma}{\gamma}
        \int_0^\infty\Psi(y^\gamma)\,dy\right)^{\gamma/(1+\gamma)},
      &\gamma>1/3 .
 \end{cases}
\end{equation}
The three cases arise from the integrability near $x=0$ of the model
integral $\int_0^a(x^\gamma+\varepsilon)^{-3}\,dx$. For $\gamma>1/3$
the integral in the third line converges because $\Psi(z)\sim(8z^3)^{-1}$
as $z\to\infty$. We use the unique smooth representative of an element of
$\T_\gamma(\infty)$ provided by Theorem~\ref{thm:char}. With this notation
we state the sharp time radii and the sharp transverse width.

\begin{theorem}\label{thm:geom}
Let $\gamma\ge0$ and $h\in\T_\gamma(\infty)$.

$(1)$ There is a constant $C>0$ depending only on $\gamma,a,b$ such that
for every $0\le\delta<1$, all integers $k\ge0$ and $n\ge1$, and all $t\ge0$,
\begin{equation}\label{eq:time-sharp}
|\partial_t^kh_n(t)|\le C(2k)!\,R_\gamma(\delta)^{-2k}
 e^{-\delta n\pi\rho_\gamma}\|h\|_{\E_\gamma}.
\end{equation}
For each fixed $\delta$, no larger radius gives this estimate uniformly
in $h,k,n,t$. The radius is positive and strictly decreasing on $[0,1)$,
with $R_\gamma(0)=a/\sqrt2$. Writing $\epsilon=1-\delta$, we have,
as $\epsilon\downarrow0$,
\begin{equation}\label{eq:radius-asymptotics}
 R_\gamma(1-\epsilon)\sim a\kappa_\gamma
 \begin{cases}
  \epsilon^{3/4}, &0\le\gamma<1/3,\\
  \epsilon^{3/4}\big(\log(1/\epsilon)\big)^{1/4},
       &\gamma=1/3,\\
  \epsilon^{1/(1+\gamma)}, &\gamma>1/3 .
 \end{cases}
\end{equation}
At $\delta=1$ no positive radius gives such a bound.

$(2)$\label{2} For every $t\ge0$, the function $y\mapsto h(t,y)$ extends
holomorphically to the open strip
$\{\zeta\in\mathbb C\mid |\operatorname{Im}\zeta|<\rho_\gamma\}$.
There exist $h_\star\in\T_\gamma(\infty)$ and a set
$E\subset(0,\infty)$ of positive measure such that, for every $t\in E$,
$h_\star(t,\cdot)$ has no holomorphic extension to any strip
$|\operatorname{Im}\zeta|<\varrho$ with $\varrho>\rho_\gamma$.
\end{theorem}

We next pass to the local formulation. Theorem~\ref{thm:geom} describes
the global regularity of every trackable output on the half line. At a
fixed interior time only the profile remains, and the question becomes
which profiles can occur. For finite $T$, the evaluation at a time
$t_0\in(0,T)$ is well defined by Theorem~\ref{thm:char} $(3)$.
Indeed, any two smooth extensions that agree almost everywhere on
$(0,T)\times(0,1)$ agree everywhere there.

The strip condition of Theorem~\ref{thm:geom} is necessary. Fourier
inversion of the weighted condition leads to a finer coefficient
condition. The next result shows that this condition is also sufficient.
The exponential factor in the weight on the squared coefficients is
$e^{2n\pi\rho_\gamma}$. For $\tau\ge\pi$ define the remaining factor by
\begin{equation}\label{eq:profile-weight}
 M_\gamma(\tau)=
 \begin{cases}
  \tau^{\,1/2+1/(1+\gamma)}, & 0\le\gamma<1/3,\\
  \tau^{5/4}\sqrt{\log\tau}, & \gamma=1/3,\\
  \tau^{\,2-1/(1+\gamma)}, & \gamma>1/3 .
 \end{cases}
\end{equation}
Since $P_\gamma(0,\tau)^2=\tau^{2+1/(1+\gamma)}$,
\eqref{eq:radius-asymptotics} with $\epsilon=1/\tau$ gives
\begin{equation}\label{eq:profile-radius}
 M_\gamma(\tau)\sim
 \left(\frac{P_\gamma(0,\tau)R_\gamma(1-1/\tau)}{a\kappa_\gamma}\right)^2
 \qquad(\tau\to\infty).
\end{equation}
Thus at $\gamma=1/3$ the fourth root of the logarithm in the time
radius yields the square root of the logarithm in the profile weight.

\begin{theorem}[Profiles at a prescribed time]\label{thm:profiles}
Let $\gamma\ge0$, $T\in(0,\infty]$ and $0<t_0<T$. For $g\in L^2(0,1)$
write $g_n=\int_0^1g(y)e_n(y)\,dy$. There exists
$h\in\T_\gamma(T)$ with $h(t_0,\cdot)=g$ in $L^2(0,1)$ if and only if
\begin{equation}\label{eq:profile-class}
 \sum_{n\ge1} M_\gamma(n\pi)e^{2n\pi\rho_\gamma}|g_n|^2<\infty .
\end{equation}
For every open interval $I$ with $t_0\in I\subset(0,T)$,
such an output can be chosen with compact time support in $I$.
\end{theorem}

\begin{remark}\label{rem:profile-threshold}
For $0\le\gamma\le1/3$, replacing $M_\gamma(\tau)$ in
\eqref{eq:profile-class} by $\tau^{2-1/(1+\gamma)}$ strictly enlarges the
class of profiles. This shows that the logarithmic factor at
$\gamma=1/3$ and the power differences for $\gamma<1/3$ are genuine.
\end{remark}

The preceding results also show how the tracking spaces depend on
$\gamma$. As $\gamma$ increases, the optimal strip half-width
$\rho_\gamma$ decreases. The weight in \eqref{eq:explicit-class} gives
inclusion of the output spaces, and \eqref{eq:profile-class} gives
strictness at each interior time. Combining these two monotonicities
yields the following strict inclusion.

\begin{corollary}[Strict inclusion of output spaces]\label{cor:strict-inclusion}
For $0\le\gamma_1<\gamma_2$ and $T\in(0,\infty]$,
\[
 \T_{\gamma_1}(T)\subsetneq\T_{\gamma_2}(T).
\]
For every $t_0\in(0,T)$ and every open interval $I$ with
$t_0\in I\subset(0,T)$, there exists
$h\in\T_{\gamma_2}(T)$ with compact time support in $I$ such that no
output in $\T_{\gamma_1}(T)$ has the same profile at $t_0$.
\end{corollary}

\subsection{Comparison with null controllability}\label{subsec:null}

We now compare tracking with the classical notion of null controllability
for the same equation. The strict inclusions of
Corollary~\ref{cor:strict-inclusion} hold for every pair
$\gamma_1<\gamma_2$, including pairs that cross the null controllability
threshold $\gamma=1$. Thus the monotonicity of the tracking spaces holds
across that threshold. For a precise comparison we keep the same control
strip $\omega$ and allow arbitrary initial data in \eqref{eq:system}.

\begin{definition}\label{def:null}
For $T>0$ the Grushin equation obtained from \eqref{eq:system} by
replacing $f(0,\cdot)=0$ by $f(0,\cdot)=f_0$ with $f_0\in L^2(\Omega)$
is null controllable in time $T$ if for every $f_0\in L^2(\Omega)$ there
exists $u\in L^2((0,T)\times\omega)$ such that the corresponding
solution satisfies $f(T,\cdot)=0$ in $\Omega$. The minimal null control
time is the infimum of the times $T>0$ for which this property holds.
\end{definition}

The null controllability threshold for this problem is sharp. We record
it before relating the minimal time to the geometry of the tracking
spaces.

\begin{remark}\label{rem:gamma-threshold}
For $0<\gamma<1$ null controllability holds in every positive time, and
for $\gamma>1$ it holds in no positive time \cite[Theorem 1]{BCG}. At
$\gamma=1$ the minimal time is positive \cite{ABM}. The next corollary identifies this minimal time with the critical
transverse holomorphy half-width in Theorem~\ref{thm:geom}.
\end{remark}

\begin{corollary}[Minimal null control time and strip width]\label{cor:time}
Let $\gamma=1$. For the strip $\omega=(a,b)\times(0,1)$, null
controllability in time $T>0$ holds if and only if $T>a^2/2$.
The minimal null control time is
\[
 \rho_1=\Phi_1(a)=\frac{a^2}{2}.
\]
It equals the supremum of all $\varrho>0$ such that, for every
$h\in\T_1(\infty)$ and almost every $t>0$, the profile $h(t,\cdot)$
extends holomorphically to $|\operatorname{Im}\zeta|<\varrho$.
\end{corollary}

\begin{remark}\label{rem:two-control-notions}
At \(\gamma=1\) the minimal null control time in Corollary~\ref{cor:time}
and the critical transverse holomorphy half-width in
Theorem~\ref{thm:geom} are the same quantity. The two critical values
appearing in the paper have different origins. The value \(1/3\) in
Theorem~\ref{thm:geom} and Theorem~\ref{thm:profiles} comes from the
integrability of the model integral, while \(\gamma=1\) in
Remark~\ref{rem:gamma-threshold} is the critical degeneracy parameter for
null controllability.
Moreover, for every \(T>0\) the set \(\T_\gamma(T)\) contains a nonzero
output. Indeed, choose \(t_0\in(0,T)\). The profile \(g=e_1\) satisfies
\eqref{eq:profile-class}, so Theorem~\ref{thm:profiles} yields
\(h\in\T_\gamma(T)\) with \(h(t_0,\cdot)=e_1\). Consequently the infimum
of the times \(T>0\) for which \(\T_\gamma(T)\) contains a nonzero output
is zero. In other words, exact output tracking of nonzero outputs has no
positive minimal time.
\end{remark}

\section{Auxiliary results}\label{sec:aux}

This section collects the well-posedness, the modal structure and the Green
kernel estimates used in the proofs of the main results. The proofs of
the Green kernel estimates, the integral bound for squared solutions and
the single-mode range criterion are given in the appendix. 

\subsection{Well-posedness and mode decomposition}\label{subsec:aux-well}

Let $V$ be the closure of $C^\infty_c(\Omega)$ for the norm
$\big(\int_\Omega(f_x^2+|x|^{2\gamma}f_y^2)\big)^{1/2}$. For $T>0$ a function
$f\in C([0,T];L^2(\Omega))\cap L^2(0,T;V)$ is called a weak solution of
\eqref{eq:system} if $f(0,\cdot)=0$ and
\[
\int_0^T\!\!\int_\Omega\Big(-f\partial_t\varphi+f_x\varphi_x
+|x|^{2\gamma}f_y\varphi_y\Big)\,dxdydt
=\int_0^T\!\!\int_\Omega\1_\omega u\,\varphi\,dxdydt
\]
for every $\varphi\in C^\infty_c((0,T)\times\Omega)$. We extend $u$ by zero
outside $\omega$ and denote by $u_n$ its $n$-th coefficient against $e_n$. For
$\gamma>0$ the form
$(f,\varphi)\mapsto\int_\Omega(f_x\varphi_x+|x|^{2\gamma}f_y\varphi_y)$ is
closed and densely defined on $L^2(\Omega)$, so that
\cite[Section 2.1 and Proposition 1]{BCG} provide the existence and uniqueness
of the weak solution. For $\gamma=0$ the same construction applies with
$|x|^{2\gamma}=1$, in which case $V=H^1_0(\Omega)$.
The bound in \cite[Proposition 1]{BCG} depends on the time horizon.
The following uniform estimate
is obtained by testing the weak formulation. The lemma also gives the
modal equation and identifies the Fourier coefficients of the trace.

\begin{lemma}\label{lem:modes}
Let $\gamma\ge0$, $T>0$ and $u\in L^2((0,T)\times\omega)$. Then
\eqref{eq:system} has a unique weak solution
$f\in C([0,T];L^2(\Omega))\cap L^2(0,T;V)$, and there is an absolute
constant $C>0$ such that
\[
\sup_{0\le t\le T}\|f(t)\|^2_{L^2(\Omega)}
+\int_0^T\!\!\int_\Omega\Big(f_x^2+|x|^{2\gamma}f_y^2\Big)\,dxdydt
\le C\|u\|^2_{L^2((0,T)\times\omega)} .
\]
Moreover the following assertions hold.

$(1)$ For every $n\ge1$ and every $\psi\in H^1_0(-1,1)$ the function
$t\mapsto\int_{-1}^1f_n(t,x)\psi(x)\,dx$ is absolutely continuous on
$[0,T]$, and
\[
\frac{d}{dt}\int_{-1}^1f_n\psi\,dx
+\int_{-1}^1\Big((f_n)_x\psi_x+(n\pi)^2|x|^{2\gamma}f_n\psi\Big)\,dx
=\int_{-1}^1\1_{(a,b)}u_n\psi\,dx
\]
for almost every $t\in(0,T)$, while $f_n(0,\cdot)=0$. In particular $f_n$ is
the solution of \eqref{eq:mode} in the weak sense given by this identity.

$(2)$ The trace \eqref{eq:output} belongs to $L^2((0,T)\times(0,1))$, one has
$h_n(t)=f_n(t,0)$ for almost every $t$ and every $n\ge1$, and
\[
\sum_{n\ge1}\|h_n\|^2_{L^2(0,T)}\le C\|u\|^2_{L^2((0,T)\times\omega)} .
\]
\end{lemma}

\begin{proof}
For $\gamma>0$ the construction in \cite[Section 2.1 and the proof of
Proposition 1]{BCG} gives a solution in the stated energy space with
zero initial data. The same construction applies to the Dirichlet
Laplacian when $\gamma=0$.

For any weak solution, spatial density gives the equation in the dual
$V^\ast$ of $V$, with $\partial_t f\in L^2(0,T;V^\ast)$. On a compact
subinterval of $(0,T)$ convolve this equation in time with a smooth
approximate identity and test it with the time convolution of $f$.
The latter converges to $f$ in $L^2$ in time with values in $V$ and
uniformly in time with values in $L^2(\Omega)$. Passing to the limit
and then using continuity at the endpoints gives, for $0<t\le T$,
\[
\|f(t)\|^2_{L^2(\Omega)}+2\int_0^t\!\!\int_\Omega
\Big(f_x^2+|x|^{2\gamma}f_y^2\Big)\,dxdyds
=2\int_0^t\!\!\int_\Omega\1_\omega u\,f\,dxdyds
\]
by $f(0)=0$. The identity applied to a difference of solutions proves
uniqueness. By density, $f$ has $H^1_0(-1,1)$ sections in $x$ for almost
every $(t,y)$. Thus $\|f\|_{L^2(\Omega)}\le2\|f_x\|_{L^2(\Omega)}$
at almost every time. The right hand side of the energy identity is at most
\[
\int_0^t\!\!\int_\Omega f_x^2\,dxdyds+
4\|u\|^2_{L^2((0,T)\times\omega)} .
\]
Moving the first term to the left bounds both the supremum of the
squared state norm and the total dissipation by
$4\|u\|^2_{L^2((0,T)\times\omega)}$. Their sum has the asserted bound
with $C=8$.

For (1), fix $\psi\in H^1_0(-1,1)$ and $n\ge1$. The product $\psi e_n$
belongs to $H^1_0(\Omega)\subset V$, and the modal projection maps $V$
continuously into $H^1_0(-1,1)$ by Cauchy--Schwarz and density.
As in \cite[Proposition 2]{BCG}, integrate by parts first for smooth
compactly supported approximations to $f(t)$ in $V$. Since
$e_n''=-(n\pi)^2e_n$, passage to the limit gives, for almost every $t$,
\[
\int_\Omega|x|^{2\gamma}f_y\psi\,\partial_y e_n\,dxdy
=(n\pi)^2\int_\Omega|x|^{2\gamma}f\psi e_n\,dxdy .
\]
For $\chi\in C^\infty_c(0,T)$ the test function $\chi\psi e_n$ is
admissible by density. Using the definitions of $f_n$ and $u_n$ gives
\[
\begin{aligned}
 &-\int_0^T\chi'(t)\int_{-1}^1f_n(t,x)\psi(x)\,dx\,dt+\int_0^T\chi(t)\int_{-1}^1\Big((f_n)_x\psi_x
 +(n\pi)^2|x|^{2\gamma}f_n\psi\Big)\,dx\,dt\\
 &=\int_0^T\chi(t)\int_{-1}^1\1_{(a,b)}u_n\psi\,dx\,dt .
\end{aligned}
\]
The distributional derivative of $t\mapsto\int_{-1}^1 f_n(t,x)\psi(x)\,dx$
therefore belongs to $L^2(0,T)$. This proves the absolute continuity and
the identity in (1). Continuity of the modal projection gives $f_n(0)=0$.

For (2), the fundamental theorem of calculus and Cauchy--Schwarz give
\begin{equation}\label{eq:trace-one-dim}
 |g(0)|^2=\left|\int_{-1}^0g'(x)\,dx\right|^2
 \le\int_{-1}^1|g'(x)|^2\,dx,\qquad g\in H^1_0(-1,1).
\end{equation}
Applying this to the sections of $f$ gives an $L^2$ trace. Parseval's
identity in $y$ yields
\begin{equation}\label{eq:modes-trace-bound}
\sum_{n\ge1}\|h_n\|^2_{L^2(0,T)}
\le\int_0^T\!\!\int_\Omega f_x^2\,dxdydt
\le4\|u\|^2_{L^2((0,T)\times\omega)} .
\end{equation}
The identity $h_n(t)=f_n(t,0)$ follows from
\[
\int_0^1\big|f(t,x,y)-f(t,0,y)\big|^2\,dy
\le|x|\int_0^1\!\!\int_{-1}^1|f_x(t,s,y)|^2\,dsdy\to0\qquad(x\to0),
\]
which holds for almost every $t$, together with the continuity in $x$ of
$f_n(t,\cdot)\in H^1(-1,1)$. The energy estimate and the trace estimate also
hold, with the same proof, for the one-dimensional equation obtained from
\eqref{eq:mode} by replacing $(n\pi)^2$ by $\tau^2$, for every $\tau>0$.
\end{proof}

\subsection{The Green kernel and its size}\label{subsec:aux-green}
We first record a lower bound for a quadratic integral of the endpoint solution.
This bound is used in the construction of the inverse of the single-mode
control-to-output map.

\begin{lemma}\label{lem:square}
Let $\gamma\ge0$, $\tau\ge\pi$ and $s\in\overline{\mathbb C_+}$.
Let $F_s$ solve
\[
 -F_s''+(\tau^2|x|^{2\gamma}+s)F_s=0\quad\text{in }(-1,1),
 \qquad F_s(1)=0,\quad F_s'(1)=1 .
\]
Then
\begin{equation}\label{eq:square-bound}
 \left|\int_a^b F_s(x)^2\,dx\right|
 \ge \frac1{\sqrt{3}}\int_a^b |F_s(x)|^2\,dx .
\end{equation}
\end{lemma}

The proof is given in the appendix \ref{app:square}.

\begin{lemma}\label{lem:green}
Let $\gamma\ge0$, $\tau\ge\pi$ and $s\in\overline{\mathbb C_+}$.
Then
\begin{equation}\label{eq:green-bounds}
 \|\mathcal G_{s,\tau}(0,\cdot)\|_{L^2(a,b)}^{-1}
 \asymp P_\gamma(|s|,\tau)\,e^{\operatorname{Re}\Lambda_\gamma(s,\tau)} .
\end{equation}
In particular, there are constants $c,C>0$ depending only on
$\gamma,a,b$ such that for every $\xi\in\R$,
\[
 c\,(\tau^2+|\xi|)^{1/2}W_\gamma(\xi,\tau)
 \le\mathcal N(\xi,\tau)
 \le C(1+|\xi|+\tau)^2W_\gamma(\xi,\tau).
\]
\end{lemma}

The proof is given in the appendix \ref{app:green}. We write $W_0$ for $W_\gamma$ with $\gamma=0$.

The next remark describes the constant-coefficient limit of
\eqref{eq:green-bounds} and shows that the ratio of $\mathcal N$ to the
exponential weight is unbounded.

\begin{remark}\label{R3}
The constants in Lemma \ref{lem:green} are not claimed to be sharp.
For $\gamma=0$ put $z=\sqrt{\tau^2+i\xi}$. Solving the constant
coefficient equation with the Dirichlet conditions gives
\[
\mathcal G_{i\xi,\tau}(0,x)=\frac{\sinh(z(1-x))}{2z\cosh z},
\qquad 0<x<1 .
\]
For fixed $\tau\ge\pi$ this is $e^{-zx}(1+o(1))/(2z)$ uniformly on
$[a,b]$ as $|\xi|\to\infty$. Consequently
\[
\|\mathcal G_{i\xi,\tau}(0,\cdot)\|^2_{L^2(a,b)}
\sim\frac{e^{-2a\operatorname{Re}z}}{8|z|^2\operatorname{Re}z}.
\]
Since $\operatorname{Re}z/|z|\to1/\sqrt2$, we obtain
\begin{equation}\label{eq:R3-asym}
\mathcal N(\xi,\tau)
=\bigl(2^{5/4}+o(1)\bigr)|i\xi+\tau^2|^{3/4}W_0(\xi,\tau)
\qquad (|\xi|\to\infty),
\end{equation}
which shows that $\mathcal N/W_0$ is unbounded.
\end{remark}

\subsection{The range of a single mode operator}\label{subsec:aux-range}

We now characterise the range of the single-mode control-to-output map.
The proof uses the Laplace transform and a vector-valued Hardy space. We
recall the definition and the norm identity which are used below.

For a complex Hilbert space $\mathcal B$ we use the Hardy space
$H^2(\mathbb C_+;\mathcal B)$ of holomorphic functions $G$ for which
\[
\|G\|_{H^2}^2=\sup_{\sigma>0}\int_\R\|G(\sigma+i\xi)\|_{\mathcal B}^2\,d\xi
<\infty .
\]
We omit $\mathcal B$ in the scalar case. By the Hilbert space version
of Paley--Wiener \cite[Theorem 8.1.2 and Corollary 8.1.3]{STW},
these functions are exactly the Laplace transforms of
$g\in L^2(0,\infty;\mathcal B)$. Plancherel's identity applied to
$e^{-\sigma t}g(t)$ gives the $L^2$ boundary value $G(i\cdot)$ and
\begin{equation}\label{eq:hardy-norm}
\|G\|_{H^2}^2=\int_\R\|G(i\xi)\|_{\mathcal B}^2\,d\xi
=2\pi\|g\|_{L^2(0,\infty;\mathcal B)}^2.
\end{equation}

\begin{lemma}\label{lem:hardy}
Let $\mathcal B$ be a complex Hilbert space and let $\mathcal B^\ast$
denote its continuous complex-linear dual. Let
$J:\mathbb C_+\to\mathcal B$ and $\nu:\mathbb C_+\to\mathcal B^\ast$ be
holomorphic maps satisfying
\[
\nu(s)J(s)=1,\qquad s\in\mathbb C_+ .
\]
Assume that $J$ and $\nu$ extend continuously to the closed half plane
$\{s\in\mathbb C:\operatorname{Re}s\ge0\}$ and that there exist
$\kappa\in(0,1)$ and $C>0$ such that
\[
\|J(s)\|\le Ce^{C|s|^{\kappa}},\qquad
\|J(s)\|\le C\|\nu(s)\|^{-1},
\qquad \operatorname{Re}s\ge0 .
\]
Then, for every $F\in H^2(\mathbb C_+)$, the function $s\mapsto F(s)J(s)$
belongs to the $\mathcal B$-valued Hardy space $H^2(\mathbb C_+;\mathcal B)$
if and only if
\[
\int_\R|F(i\xi)|^2\|\nu(i\xi)\|^{-2}\,d\xi<\infty .
\]
\end{lemma}

\begin{proof}
If $FJ\in H^2(\mathbb C_+;\mathcal B)$, its boundary value is
$F(i\xi)J(i\xi)$ almost everywhere. Indeed, on each compact interval
$J(\sigma+i\cdot)$ converges uniformly, while $F(\sigma+i\cdot)$
converges in $L^2$. The identity $\nu(i\xi)J(i\xi)=1$ gives
$\|J(i\xi)\|\ge\|\nu(i\xi)\|^{-1}$, so \eqref{eq:hardy-norm} proves
necessity.

Conversely, assume the weighted integral is finite. Fix
$\kappa<\alpha<1$. For $\varepsilon>0$, the principal power satisfies
$\operatorname{Re}s^\alpha\ge\cos(\pi\alpha/2)|s|^\alpha$, so
$e^{-\varepsilon s^\alpha}J(s)$ is bounded and holomorphic on
$\mathbb C_+$. Hence $G_\varepsilon(s)=e^{-\varepsilon s^\alpha}F(s)J(s)$
belongs to $H^2(\mathbb C_+;\mathcal B)$. Identifying its boundary
values as above gives
\[
\|G_\varepsilon\|_{H^2}^2
\le\int_\R|F(i\xi)|^2\|J(i\xi)\|^2\,d\xi
\le C^2\int_\R |F(i\xi)|^2\|\nu(i\xi)\|^{-2}\,d\xi .
\]
Fatou's lemma on each line $\operatorname{Re}s=\sigma>0$ gives the
same bound for the integral of $\|FJ\|^2$ there. Taking the supremum
over $\sigma$ proves sufficiency.
\end{proof}

The range criterion now follows from the representation of the Green kernel
and from Lemma~\ref{lem:hardy}.
\begin{lemma}\label{lem:range}
Let $\gamma\ge0$ and $\tau\ge\pi$. For
$u\in L^2((0,\infty)\times(a,b))$ let $f$ solve \eqref{eq:mode}
with $(n\pi)^2$ replaced by $\tau^2$ and $u_n$ by $u$. The output
$h_u(t)=f(t,0)$ belongs to $L^2(0,\infty)$ and satisfies
\begin{equation}\label{eq:range-laplace}
 \widehat h_u(s)=\int_a^b\mathcal G_{s,\tau}(0,x)\widehat u(s,x)\,dx
\end{equation}
for $s\in\mathbb C_+$ and for $s=i\xi$ at almost every $\xi\in\R$.
For $h\in L^2(0,\infty)$ the following assertions are equivalent.
\begin{enumerate}
\item[(i)] There exists $u\in L^2((0,\infty)\times(a,b))$ with $h_u=h$.
\item[(ii)] $\displaystyle\int_\R|\mathcal F h(\xi)|^2
\mathcal N(\xi,\tau)^2\,d\xi<\infty$.
\end{enumerate}
In this case $h\in C^\infty_{(0)}[0,\infty)$. Every control in (i)
satisfies
\[
\int_\R|\mathcal F h(\xi)|^2\mathcal N(\xi,\tau)^2\,d\xi
\le2\pi\|u\|^2_{L^2((0,\infty)\times(a,b))},
\]
and one can choose a control in (i) such that
\[
\|u\|^2_{L^2((0,\infty)\times(a,b))}
\le\frac{3}{2\pi}\int_\R|\mathcal F h(\xi)|^2
\mathcal N(\xi,\tau)^2\,d\xi .
\]
\end{lemma}

The proof is given in the appendix \ref{app:range}.

\subsection{Two elementary tools}\label{subsec:aux-tools}
We record two elementary lemmas. The first one gives a sufficient condition
for the holomorphy of a Fourier series in the transverse variable, and the
second one gives the asymptotic expansion of the symbol near $\gamma=0$.

\begin{lemma}\label{lem:holo}
Let $\rho>0$ and let $(\beta_n)_{n\ge1}$ be a sequence of complex numbers
such that
\[
\sum_{n\ge1}e^{2\pi n\rho}|\beta_n|^2<\infty .
\]
Then the series $\sum_{n\ge1}\beta_ne_n(\zeta)$ converges uniformly on the
compact subsets of the strip
$\{\zeta\in\mathbb C:|\operatorname{Im}\zeta|<\rho\}$ and defines a
holomorphic function there.
\end{lemma}

\begin{proof}
We record that, for every $\zeta\in\mathbb C$ and every $n\ge1$,
\[
|\sin(n\pi\zeta)|
\le\frac{e^{\pi n|\operatorname{Im}\zeta|}+e^{-\pi n|\operatorname{Im}\zeta|}}2
\le e^{\pi n|\operatorname{Im}\zeta|}.
\]
Indeed,
\[
\sin(n\pi\zeta)=\frac{1}{2i}\big(e^{i\pi n\zeta}-e^{-i\pi n\zeta}\big),
\qquad
|e^{\pm i\pi n\zeta}|=e^{\mp\pi n\operatorname{Im}\zeta}.
\]
Consequently
\[
|e_n(\zeta)|\le\sqrt2\,e^{\pi n|\operatorname{Im}\zeta|},
\qquad \zeta\in\mathbb C,\ n\ge1 .
\]

Let $\rho'\in(0,\rho)$. For every $\zeta\in\mathbb C$ with
$|\operatorname{Im}\zeta|\le\rho'$ and every $n\ge1$ one has
\[
|\beta_ne_n(\zeta)|
\le\sqrt2\,e^{\pi n\rho'}|\beta_n|
=\sqrt2\,e^{-\pi n(\rho-\rho')}
\Big(e^{\pi n\rho}|\beta_n|\Big).
\]
By the Cauchy--Schwarz inequality,
\[
\sum_{n\ge1}|\beta_ne_n(\zeta)|
\le\sqrt2\,
\Big(\sum_{n\ge1}e^{2\pi n\rho}|\beta_n|^2\Big)^{1/2}
\Big(\sum_{n\ge1}e^{-2\pi n(\rho-\rho')}\Big)^{1/2}<\infty ,
\]
and the right-hand side does not depend on $\zeta$. Hence the series
$\sum_{n\ge1}\beta_ne_n$ converges uniformly on the strip
$|\operatorname{Im}\zeta|\le\rho'$. Since each function $e_n$ is entire and
$\rho'\in(0,\rho)$ is arbitrary, the Weierstrass theorem on locally uniform
limits of holomorphic functions shows that the sum defines a holomorphic
function on the strip $|\operatorname{Im}\zeta|<\rho$.
\end{proof}

\begin{lemma}\label{lem:expansion}
Let $\xi\in\R$ and $\tau>0$. As $\gamma\to0^+$,
\[
\operatorname{Re}\Lambda_\gamma(i\xi,\tau)
=\operatorname{Re}\big[a(i\xi+\tau^2)^{1/2}\big]
+\gamma\,a(\log a-1)
\operatorname{Re}\big[\tau^2(i\xi+\tau^2)^{-1/2}\big]
+O(\gamma^2),
\]
and the $O(\gamma^2)$ term is uniform for $(\xi,\tau)$ in compact subsets of
$\R\times(0,\infty)$.
\end{lemma}

\begin{proof}
Fix $\xi\in\R$ and $\tau>0$. For every $x\in(0,a]$ the number
$i\xi+\tau^2x^{2\gamma}$ has positive real part, so its principal
square root is smooth in the real parameter $\gamma$. Write
\[
 \Lambda_\gamma(i\xi,\tau)=\int_0^a\big(i\xi+\tau^2x^{2\gamma}\big)^{1/2}dx .
\]
For every $x\in(0,a]$ and every $\gamma\in[0,1]$ one has
\[
|i\xi+\tau^2x^{2\gamma}|\ge\tau^2x^{2\gamma},
\qquad x^\gamma\le1,
\]
because $a<1$. Differentiation under the integral sign gives
\[
\partial_\gamma\Lambda_\gamma(i\xi,\tau)
=\int_0^a\tau^2x^{2\gamma}\log x\,
\big(i\xi+\tau^2x^{2\gamma}\big)^{-1/2}dx
\]
and
\[
\partial_\gamma^2\Lambda_\gamma(i\xi,\tau)
=\int_0^a\Big(2\tau^2x^{2\gamma}(\log x)^2
\big(i\xi+\tau^2x^{2\gamma}\big)^{-1/2}
-\tau^4x^{4\gamma}(\log x)^2
\big(i\xi+\tau^2x^{2\gamma}\big)^{-3/2}\Big)dx .
\]
The bounds
\[
\big|i\xi+\tau^2x^{2\gamma}\big|^{-1/2}\le\tau^{-1}x^{-\gamma},
\qquad
\big|i\xi+\tau^2x^{2\gamma}\big|^{-3/2}\le\tau^{-3}x^{-3\gamma}
\]
give
\[
|\partial_\gamma^2\Lambda_\gamma(i\xi,\tau)|
\le3\tau\int_0^a(\log x)^2dx
=3\tau a\big((\log a)^2-2\log a+2\big).
\]
The first and second derivatives of the integrand are bounded by
$\tau|\log x|$ and $3\tau(\log x)^2$, respectively. Both bounds are
integrable, which justifies differentiation by dominated convergence.
At $\gamma=0$,
\[
 \Lambda_0(i\xi,\tau)=a(i\xi+\tau^2)^{1/2},\qquad
 \left.\partial_\gamma\Lambda_\gamma(i\xi,\tau)\right|_{\gamma=0}
 =a(\log a-1)\tau^2(i\xi+\tau^2)^{-1/2},
\]
since $\int_0^a\log x\,dx=a(\log a-1)$. The absolute value of the
first-order Taylor remainder is at most
\[
 \frac32\,\gamma^2\tau a\big((\log a)^2-2\log a+2\big).
\]
Taking real parts completes the proof.
\end{proof}

\section{Proof of the main theorems}\label{sec:proofs}

\subsection{Proof of Theorem \ref{thm:char}}\label{subsec:proof-char}

\begin{proof}
Fix $\gamma\ge0$.

\emph{Step 1. Necessity on the half line.}
We show that $\T_\gamma(\infty)\subset\E_\gamma$. Let
$h\in\T_\gamma(\infty)$ and let $u\in L^2((0,\infty)\times\omega)$ be an
associated control. For every $n\ge1$ write $u_n$ and $h_n$ for the modes of
$u$ and $h$ against $e_n$. Since $h\in L^2((0,\infty)\times(0,1))$, each
$h_n$ belongs to $L^2(0,\infty)$. By Lemma \ref{lem:modes}, applied on
$(0,T)$ for arbitrary $T>0$, the mode $f_n$ of the state satisfies
\eqref{eq:mode} and $h_n(t)=f_n(t,0)$ for almost every $t\ge0$.

Lemma \ref{lem:range}, applied with $\tau=n\pi$, gives
$h_n\in C^\infty_{(0)}[0,\infty)$ and
\begin{equation}\label{eq:char-1}
\int_\R|\mathcal F h_n(\xi)|^2\mathcal N(\xi,n\pi)^2\,d\xi
\le2\pi\|u_n\|^2_{L^2((0,\infty)\times(a,b))} .
\end{equation}
Summing \eqref{eq:char-1} over $n$ and using the Parseval identity in the
variable $y$ gives
\[
\sum_{n\ge1}\int_\R|\mathcal F h_n(\xi)|^2\mathcal N(\xi,n\pi)^2\,d\xi
\le2\pi\|u\|^2_{L^2((0,\infty)\times\omega)}<\infty .
\]

It remains to prove that $h\in C^\infty_{(0)}((0,\infty)\times(0,1))$.
We use the elementary inequality
\[
\operatorname{Re}(i\xi+r^2)^{1/2}\ge2^{-3/2}\big(|\xi|^{1/2}+r\big),
\qquad \xi\in\R,\ r\ge0 ,
\]
which follows from
$\operatorname{Re}(i\xi+r^2)^{1/2}
=\big((\xi^2+r^4)^{1/2}+r^2\big)^{1/2}\big/\sqrt2$.
After integration in $x$ it gives
$\operatorname{Re}\Lambda_\gamma(i\xi,\tau)
\ge c_2(|\xi|^{1/2}+\tau\Phi_\gamma(a))$
for some $c_2>0$ depending only on $\gamma$ and $a$. Combining this lower
bound with Lemma \ref{lem:green} gives, for every $j\ge0$,
\[
\int_\R|\xi|^{2j}\mathcal N(\xi,n\pi)^{-2}\,d\xi\le C_je^{-c_3n},
\qquad n\ge1,
\]
where one can take $c_3=2\pi c_2\Phi_\gamma(a)>0$. The constant
$C_j$ is independent of $n$ since
\[
\int_\R|\xi|^{2j}e^{-2c_2\sqrt{|\xi|}}\,d\xi<\infty .
\]

Since $h_n\in C^\infty_{(0)}[0,\infty)$, the zero extension of $h_n$ to
$\mathbb R$ belongs to $C^\infty(\mathbb R)$, and Fourier inversion applied
to this extension yields, for every $t\ge0$,
\[
\begin{aligned}
|\partial_t^jh_n(t)|
&\le\frac1{2\pi}\int_\R|\xi|^j|\mathcal F h_n(\xi)|\,d\xi\\
&\le\frac1{2\pi}
\Big(\int_\R|\mathcal F h_n(\xi)|^2\mathcal N(\xi,n\pi)^2\,d\xi\Big)^{1/2}
\Big(\int_\R|\xi|^{2j}\mathcal N(\xi,n\pi)^{-2}\,d\xi\Big)^{1/2}.
\end{aligned}
\]
Hence
\[
\sup_{t\ge0}|\partial_t^jh_n(t)|
\le C_j'e^{-c_3n/2}
\Big(\int_\R|\mathcal F h_n(\xi)|^2\mathcal N(\xi,n\pi)^2\,d\xi\Big)^{1/2}.
\]
For every $j,k\ge0$ one has
$|\partial_y^ke_n(y)|\le\sqrt2(\pi n)^k$. The previous bound is uniform for
$t\ge0$, so the Cauchy--Schwarz inequality and the convergence of
$\sum_{n\ge1}n^{2k}e^{-c_3n}$ show that the series
$\sum_{n\ge1}h_n(t)e_n(y)$ and all its term by term derivatives converge
uniformly on $[0,\infty)\times[0,1]$. Since $h\in L^2((0,\infty)\times(0,1))$
and its modes are the functions $h_n$, this sum coincides with $h$ almost
everywhere on $(0,\infty)\times(0,1)$ and hence gives a representative of $h$
that is of class $C^\infty$ on $(0,\infty)\times(0,1)$ and extends to
$[0,\infty)\times[0,1]$. For every $j\ge0$ one also has
$\partial_t^jh(0,\cdot)=0$, because $\partial_t^jh_n(0)=0$ for every $n$ and
the convergence of the derivatives is uniform. Thus
$h\in C^\infty_{(0)}((0,\infty)\times(0,1))$ and
$\T_\gamma(\infty)\subset\E_\gamma$.

\emph{Step 2. Sufficiency on the half line.}
By Lemma \ref{lem:green}, condition
\eqref{eq:explicit-class} is equivalent to finiteness of the weighted
sum in \eqref{eq:class}. This proves necessity by Step 1.
Conversely, let $h\in L^2((0,\infty)\times(0,1))$ satisfy
\eqref{eq:explicit-class}. Each $h_n$ then satisfies condition (ii)
of Lemma \ref{lem:range} with $\tau=n\pi$. We can therefore choose
$u_n\in L^2((0,\infty)\times(a,b))$ whose corresponding state has trace
$h_n$ at $x=0$ and such that
\begin{equation}\label{eq:char-2}
\|u_n\|^2_{L^2((0,\infty)\times(a,b))}
\le\frac{3}{2\pi}\int_\R|\mathcal F h_n(\xi)|^2\mathcal N(\xi,n\pi)^2\,d\xi .
\end{equation}
Since the coefficient is independent of $n$, we have
$\sum_{n\ge1}\|u_n\|^2_{L^2((0,\infty)\times(a,b))}<\infty$ and the series
\[
u(t,x,y):=\sum_{n\ge1}u_n(t,x)e_n(y)
\]
converges in $L^2((0,\infty)\times\omega)$.

For $m\ge1$ put
\[
u^{(m)}(t,x,y):=\sum_{n=1}^mu_n(t,x)e_n(y),
\qquad
h^{(m)}(t,y):=\sum_{n=1}^mh_n(t)e_n(y).
\]
By Lemma \ref{lem:modes} and uniqueness for the modal equations, the
state driven by $u^{(m)}$ has trace $h^{(m)}$. Fix $T>0$. One has
$u^{(m)}\to u$ in $L^2((0,T)\times\omega)$ and
$h^{(m)}\to h$ in $L^2((0,T)\times(0,1))$. Applying the trace estimate of
Lemma \ref{lem:modes} to $u^{(m)}-u$ shows that the state driven by $u$
has trace $h$ on $(0,T)\times(0,1)$. Since $T>0$ is arbitrary,
$h\in\T_\gamma(\infty)$. This proves sufficiency and in particular
$\E_\gamma\subset\T_\gamma(\infty)$.

\phantomsection\label{subsec:proof-cost}
\emph{Step 3. Minimum control cost.}
Let $h\in\T_\gamma(\infty)$.
The controls producing $h$ form a nonempty affine set. The trace
estimate of Lemma \ref{lem:modes} on every finite interval implies
that this set is closed in $L^2((0,\infty)\times\omega)$. Let $d$ be the
infimum of their $L^2$ norms. For feasible $u,v$ the midpoint is feasible, so
\[
 \|u-v\|^2=2\|u\|^2+2\|v\|^2-4\|(u+v)/2\|^2
 \le 2\|u\|^2+2\|v\|^2-4d^2 .
\]
Thus every minimising sequence is Cauchy and its limit is the unique
minimiser $u_h$. Summing \eqref{eq:char-1} for $u_h$ gives the lower
bound in \eqref{eq:cost}. Summing \eqref{eq:char-2} for the control
constructed in Step 2 gives the upper bound by minimality.

To prove equality in the lower bound for a nonzero output, fix
$\tau=\pi$. Extend the notation $F_s$ of Lemma \ref{lem:square} to
all complex $s$ by the same terminal conditions and differential
equation. For $x\in[a,1]$ we have
\[
 F_{-s}(x)=x-1+\int_x^1(z-x)(\pi^2z^{2\gamma}-s)F_{-s}(z)\,dz .
\]
Successive substitution gives a series of polynomials in $s$.
Integrating each power twice bounds the term of index $j\ge0$ by
$(\pi^2+|s|)^j(1-x)^{2j+1}/(2j+1)!$ in modulus. Thus the series
converges locally uniformly and $|F_{-s}(x)|\le e^{\pi+\sqrt{|s|}}$.
For $s\in\mathbb C_+$ we have $\operatorname{Re}\sqrt{s}\ge\sqrt{|s|/2}$,
so the holomorphic function $s\mapsto e^{-2\sqrt{s}}F_{-s}|_{(a,b)}$
has $L^2(a,b)$ norm at most
$e^{\pi-(\sqrt2-1)\sqrt{|s|}}$. Its squared norm is therefore
integrable on vertical lines uniformly in $\operatorname{Re}s>0$.
By \eqref{eq:hardy-norm} and the Paley--Wiener theorem it is the
Laplace transform of a nonzero $u_1\in L^2((0,\infty)\times(a,b))$.
Conjugation symmetry makes $u_1$ real. Dominated convergence gives
$\widehat u_1(i\xi,\cdot)=e^{-2\sqrt{i\xi}}F_{-i\xi}|_{(a,b)}$
for almost every $\xi$.

Let $h$ be the output of $u(t,x,y)=u_1(t,x)e_1(y)$. Only its first
mode can be nonzero by Lemma \ref{lem:modes}. On $(0,1)$ the kernel
$\mathcal G_{i\xi,\pi}(0,\cdot)$ solves the homogeneous equation and
vanishes at $1$. It is therefore a multiple of $F_{i\xi}$,
and Lemma \ref{lem:green} shows that the multiple is nonzero. Since $F_{-i\xi}=\overline{F_{i\xi}}$, the
boundary value $\widehat u_1(i\xi,\cdot)$ is proportional to the
conjugate kernel. Equality in Cauchy--Schwarz in
\eqref{eq:range-laplace} gives
\[
 |\mathcal F h_1(\xi)|^2\mathcal N(\xi,\pi)^2
   =\|\widehat u_1(i\xi,\cdot)\|_{L^2(a,b)}^2
 \quad\text{for almost every }\xi .
\]
Thus $\|h\|_{\E_\gamma}^2=2\pi\|u\|_{L^2((0,\infty)\times\omega)}^2>0$.
By the lower bound and minimality, $u=u_h$.

\phantomsection\label{subsec:proof-finite}
\emph{Step 4. Restriction to finite intervals.}
Fix $0<T<\infty$. For $h\in\T_\gamma(T)$ extend a control $u$ producing
$h$ by zero after $T$. By uniqueness in Lemma~\ref{lem:modes}, the
solutions for this extended control on $(0,S)$, $S>T$, agree on their
common intervals and define a solution on the half line. Its trace
$\tilde h$ agrees with $h$ on $(0,T)$ and satisfies
\[
 \int_0^S\!\!\int_0^1|\tilde h(t,y)|^2\,dy\,dt
 \le4\|u\|^2_{L^2((0,T)\times\omega)}
\]
by \eqref{eq:modes-trace-bound}. Letting $S\to\infty$ gives
$\tilde h\in\T_\gamma(\infty)=\E_\gamma$.
Conversely, every element of $\E_\gamma$ is produced by a control on
the half line by Step 2. Restricting this control to $(0,T)$ produces
the restricted output by uniqueness in Lemma~\ref{lem:modes}.
\end{proof}

We record a consequence of Theorem~\ref{thm:char} and of the weight
estimate of Lemma~\ref{lem:green}.
\begin{remark}\label{rem:weight-not-replaceable}
For every $\gamma\ge0$, replacing $\mathcal N$ by $W_\gamma$
in \eqref{eq:class} strictly enlarges the class.

For $s$ with $\operatorname{Re}s>0$ set
\[
\widehat g_0(s):=e^{-a s^{1/2}}(1+s)^{-3/4},
\]
where the powers are taken with their principal branches. The function
$\widehat g_0$ is holomorphic on the half-plane $\operatorname{Re}s>0$.
For $\sigma>0$ and $\xi\in\mathbb R$ one has
\[
|\widehat g_0(\sigma+i\xi)|
=e^{-a\operatorname{Re}(\sigma+i\xi)^{1/2}}
|1+\sigma+i\xi|^{-3/4}
\le (1+\xi^2)^{-3/8},
\]
and hence
\[
\int_\R|\widehat g_0(\sigma+i\xi)|^2\,d\xi
\le\int_\R(1+\xi^2)^{-3/4}\,d\xi<\infty .
\]
The bound is independent of $\sigma$. By the Paley--Wiener theorem
\cite{PW} in the half-plane form of \cite[Corollary 8.1.3]{STW},
there exists $g_0\in L^2(0,\infty)$ such that
\[
\int_0^\infty e^{-st}g_0(t)\,dt=\widehat g_0(s),
\qquad \operatorname{Re}s>0 .
\]
Conjugation symmetry implies that $g_0$ is real. By the preceding
bound and dominated convergence, the continuous function
$\xi\mapsto\widehat g_0(i\xi)$ represents $\mathcal Fg_0$.

Moreover
\[
|\mathcal F g_0(\xi)|\sim e^{-a\sqrt{|\xi|/2}}|\xi|^{-3/4},
\qquad |\xi|\to\infty .
\]
Since $|\mathcal F g_0(\xi)|$ decays faster than any power of $|\xi|$, the
zero extension of $g_0$ to $\mathbb R$ is of class $C^\infty$. As this
extension vanishes on $(-\infty,0)$, all derivatives of $g_0$ vanish at
$t=0$. We set
\[
h_0(t,y):=g_0(t)e_1(y).
\]
Then $h_0\in L^2((0,\infty)\times(0,1))\cap
C^\infty_{(0)}((0,\infty)\times(0,1))$, and $h_{0,1}=g_0$ while
$h_{0,n}=0$ for every $n\ge2$. For $\xi\ne0$ the principal roots give
\[
 \left|\sqrt{i\xi+\pi^2x^{2\gamma}}-\sqrt{i\xi}\right|
 \le\frac{\pi^2x^{2\gamma}}{\sqrt{|\xi|}},\qquad 0<x\le a ,
\]
since the two roots lie in the same quadrant. Thus
$W_\gamma(\xi,\pi)\sim e^{a\sqrt{|\xi|/2}}$ and
\[
 \int_\R|\mathcal Fg_0(\xi)|^2W_\gamma(\xi,\pi)^2\,d\xi<\infty .
\]
By \eqref{eq:green-bounds} with $s=i\xi$ and $\tau=\pi$,
\[
 \mathcal N(\xi,\pi)^2\ge c(\pi^2+|\xi|)^{3/2}W_\gamma(\xi,\pi)^2 .
\]
Hence $|\mathcal Fg_0(\xi)|^2\mathcal N(\xi,\pi)^2$ is bounded below by
a positive constant for all sufficiently large $|\xi|$. This proves
$h_0\notin\E_\gamma$. Conversely, Lemma \ref{lem:green} gives
$\mathcal N(\xi,n\pi)\ge cW_\gamma(\xi,n\pi)$ for all $n\ge1$.
\end{remark}

\subsection{Proof of Theorem \ref{thm:geom}}\label{subsec:proof-geom}

\begin{proof}
Fix $\gamma\ge0$. Unless indicated otherwise, constants depend only on $\gamma,a,b$.

\emph{Step 1. The time radii.}
For $0\le\delta\le1$ denote the expression inside the infimum in
\eqref{eq:time-radius} by $D_\delta(v)$. Then
\[
 D_\delta(v)=(1-\delta)\rho_\gamma v+D_1(v),\qquad
 D_1(v)=\int_0^a\Psi(vx^\gamma)\,dx .
\]
For $z\ge0$, the identity
$(\operatorname{Re}\sqrt{z^2+i})^2=(\sqrt{z^4+1}+z^2)/2$ gives
\begin{equation}\label{eq:phase-tail}
 \Psi(z)=\frac{1}{2(\sqrt{z^4+1}+z^2)
                  (\operatorname{Re}\sqrt{z^2+i}+z)}
 \sim \frac{1}{8z^3}\qquad(z\to\infty).
\end{equation}
In particular the integral in \eqref{eq:radius-constant} is finite
for $\gamma>1/3$. Moreover,
\[
 \Psi'(z)=\operatorname{Re}\frac{z}{\sqrt{z^2+i}}-1<0,\qquad
 \Psi''(z)=\operatorname{Re}\big(i(z^2+i)^{-3/2}\big)>0 ,
\]
since $|z/\sqrt{z^2+i}|<1$ and $0<\arg(z^2+i)\le\pi/2$.
Thus $D_1$ is positive, strictly decreasing and strictly convex.
Differentiation under the integral on bounded $v$ intervals gives
$D_\delta'(0)=-\delta\rho_\gamma$.

Fix $0\le\delta<1$. Since $D_\delta(v)\ge(1-\delta)\rho_\gamma v$,
it has a unique minimiser $v_\delta$ and its minimum is positive.
For $\delta=0$ the minimiser is zero and $R_\gamma(0)=a/\sqrt2$.
For $\delta>0$, $D_\delta'(0)<0$, so $v_\delta>0$ and
$R_\gamma(\delta)<D_\delta(0)=a/\sqrt2$.
If $0<\delta_1<\delta_2<1$, then
\[
 R_\gamma(\delta_2)\le D_{\delta_2}(v_{\delta_1})
 =R_\gamma(\delta_1)-(\delta_2-\delta_1)\rho_\gamma v_{\delta_1}
 <R_\gamma(\delta_1).
\]

\emph{Step 2. The derivative estimate.}
Set $R=R_\gamma(\delta)$. For $\xi\ne0$, scaling and conjugation give
\begin{equation}\label{eq:geom-1}
 \operatorname{Re}\Lambda_\gamma(i\xi,\tau)-\delta\tau\rho_\gamma
 =\sqrt{|\xi|}\,D_\delta\!\left(\frac{\tau}{\sqrt{|\xi|}}\right)
 \ge R\sqrt{|\xi|}.
\end{equation}
The inequality also holds at $\xi=0$. For $\tau\ge\pi$,
\eqref{eq:prefactor} gives
$P_\gamma(|\xi|,\tau)^2\ge(1+|\xi|)^{3/2}$. Hence by
Lemma~\ref{lem:green}, \eqref{eq:geom-1} and
$(R\sqrt{|\xi|})^{2k}e^{-R\sqrt{|\xi|}}\le(2k)!$,
\begin{equation}\label{eq:geom-4}
\begin{aligned}
 e^{2\delta\tau\rho_\gamma}\int_\R|\xi|^{2k}
         \mathcal N(\xi,\tau)^{-2}\,d\xi
 &\le C\int_\R
    \frac{|\xi|^{2k}e^{-2R\sqrt{|\xi|}}}{(1+|\xi|)^{3/2}}\,d\xi\\
 &\le 4C((2k)!)^2 R^{-4k}.
\end{aligned}
\end{equation}
Here $\int_\R(1+|\xi|)^{-3/2}\,d\xi=4$, so $C$ is independent of $\delta$.
By Fourier inversion and Cauchy--Schwarz,
\[
 |\partial_t^k h_n(t)|
 \le\frac{\|h\|_{\E_\gamma}}{2\pi}
 \left(\int_\R |\xi|^{2k}\mathcal N(\xi,n\pi)^{-2}\,d\xi\right)^{1/2}.
\]
Applying \eqref{eq:geom-4} with $\tau=n\pi$ proves \eqref{eq:time-sharp}.

\emph{Step 3. Holomorphic extension.}
Fix $0<\varrho<\rho_\gamma$. The real part of the square root is at
least both $\tau x^\gamma$ and $\sqrt{|\xi|/2}$. Taking a convex
combination and integrating gives
\[
 \operatorname{Re}\Lambda_\gamma(i\xi,\tau)
 \ge\tau\varrho+(1-\varrho/\rho_\gamma)a\sqrt{|\xi|/2}.
\]
By Lemma \ref{lem:green} the integral of $\mathcal N(\xi,\tau)^{-2}$
over $\xi$ is at most $C_\varrho e^{-2\tau\varrho}$, where
$C_\varrho$ is independent of $\tau\ge\pi$. Applying Cauchy--Schwarz
to each Fourier inversion integral before summing gives
\[
 \sum_{n\ge1} e^{2n\pi\varrho}|h_n(t)|^2
 \le C_\varrho\sum_{n\ge1}\int_\R
   |\mathcal Fh_n(\xi)|^2\mathcal N(\xi,n\pi)^2\,d\xi
 =C_\varrho\|h\|_{\E_\gamma}^2
\]
for every $t\ge0$. By Lemma \ref{lem:holo} the same sine series
converges locally uniformly throughout $|\operatorname{Im}\zeta|<\rho_\gamma$.
On the real interval the sum equals the smooth representative constructed
in the proof of Theorem \ref{thm:char}.

\emph{Step 4. Sharpness of the strip.}
Let $\psi$ have Laplace transform $\widehat\psi(s)=e^{-4\sqrt{s}}$.
Such a real, nonzero function in $L^2(0,\infty)$ exists by
\eqref{eq:hardy-norm} and the Paley--Wiener theorem, since this transform
has conjugation symmetry and
\[
 |\widehat\psi(\sigma+i\xi)|\le e^{-2\sqrt2\sqrt{|\xi|}}
 \quad(\sigma\ge0).
\]
All polynomial multiples of $\mathcal F\psi$ are integrable. Fourier
inversion makes the zero extension smooth, with all derivatives zero
at $t=0$.

For any two numbers in the closed right half-plane, their principal
square roots have arguments differing by at most $\pi/2$ when nonzero.
Hence the modulus of the difference of the roots is at most that of
their sum. Factoring the difference of the numbers gives
\begin{equation}\label{eq:geom-upper}
 |\Lambda_\gamma(i(\xi+\eta),\tau)-\Lambda_\gamma(i\xi,\tau)|
 \le a\sqrt{|\eta|},\qquad \xi,\eta\in\R .
\end{equation}
Define
\[
 h_\star(t,y)=\psi(t)\sum_{n\ge1}n^{-3}e^{-\pi n\rho_\gamma}e_n(y).
\]
The spatial series and all its derivatives converge uniformly on
$[0,1]$. Thus $h_\star$ is square integrable, smooth and flat at $t=0$.
Since $\Lambda_\gamma(0,n\pi)=n\pi\rho_\gamma$, Lemma \ref{lem:green}
and \eqref{eq:geom-upper} give
\[
\sum_{n\ge1}\int_\R|\mathcal F h_{\star,n}(\xi)|^2\mathcal N(\xi,n\pi)^2\,d\xi
\le C\sum_{n\ge1}n^{-2}\int_\R
 (1+|\xi|)^4e^{-(4\sqrt2-2a)\sqrt{|\xi|}}\,d\xi<\infty .
\]
By Theorem \ref{thm:char}, $h_\star\in\T_\gamma(\infty)$.

Let $S$ denote the spatial sum defining $h_\star$. Differentiating on
compact substrips, for $0<z<\rho_\gamma$ we get
\[
 |S''(iz)|=\sqrt2\,\pi^2\sum_{n\ge1}
 \frac{e^{-n\pi\rho_\gamma}\sinh(n\pi z)}{n}
 \longrightarrow\infty\qquad(z\uparrow\rho_\gamma).
\]
Indeed, the terms in the sum increase to
$(1-e^{-2n\pi\rho_\gamma})/(2n)$. A holomorphic extension through
$i\rho_\gamma$ would have locally bounded second derivative there.
Taking $E=\{t>0\mid\psi(t)\ne0\}$, a set of positive measure, proves (2).

\emph{Step 5. Sharpness of the time radii.}
Fix $0\le\delta<1$ and use $R$ and $v_\delta$ from Steps 1 and 2.
Fix $t_0\in E$. Constants in this step may also depend on $\delta,t_0$.
For $k\ge1$ put $r_k=2k/R$ and choose a positive integer $n_k$
nearest to $v_\delta r_k/\pi$ among positive integers. Write
$\tau_k=n_k\pi$. Then $\tau_k/r_k\to v_\delta$, including the case
$v_\delta=0$, when $n_k=1$. Consider the complex function
\[
 H_k(t,y)=\psi(t)e^{ir_k^2t}e_{n_k}(y).
\]
Use the same weighted norm on the complexification of $\E_\gamma$.
The transform of its only nonzero coefficient is
$\mathcal F\psi(\xi-r_k^2)$. By Lemma \ref{lem:green} and
\eqref{eq:geom-upper}, changing variables to $\eta=\xi-r_k^2$ gives
\[
 \|H_k\|_{\E_\gamma}
 \le C(1+r_k^2+\tau_k)^2
             e^{\operatorname{Re}\Lambda_\gamma(ir_k^2,\tau_k)} .
\]
Here the squared integral left after removing these factors is bounded
by a constant times the finite integral in Step 4. Thus $H_k$ belongs
to the complexified class. Fourier inversion gives
\[
 \frac{\partial_t^k (H_k)_{n_k}(t_0)}
      {e^{ir_k^2t_0}(ir_k^2)^k}
 =\frac1{2\pi}\int_\R e^{it_0\eta}
 \left(1+\frac{\eta}{r_k^2}\right)^k\mathcal F\psi(\eta)\,d\eta
 \longrightarrow\psi(t_0).
\]
Indeed, the multiplier tends to one pointwise and its modulus is at
most $(1+\sqrt{|\eta|}/r_k)^{2k}\le e^{R\sqrt{|\eta|}}$.
Since $R\le a/\sqrt2<2\sqrt2$, the decay in Step 4 permits
dominated convergence.

Choose a real phase $\theta_k$ so that
$e^{-i\theta_k}\partial_t^k(H_k)_{n_k}(t_0)$ is real and nonnegative,
and put $h^{(k)}=\operatorname{Re}(e^{-i\theta_k}H_k)$.
Conjugation preserves the norm because $\mathcal N$ is even in $\xi$
by conjugation of the resolvent. Hence
$\|h^{(k)}\|_{\E_\gamma}\le\|H_k\|_{\E_\gamma}$ and
$h^{(k)}\in\T_\gamma(\infty)$ by Theorem \ref{thm:char}. For large $k$,
\[
 \frac{|\partial_t^k h^{(k)}_{n_k}(t_0)|}
 {(2k)!\,e^{-\delta\tau_k\rho_\gamma}\|h^{(k)}\|_{\E_\gamma}}
 \ge
 \frac{c\,r_k^{2k}e^{-r_kD_\delta(\tau_k/r_k)}}
 {(2k)!(1+r_k^2+\tau_k)^2}.
\]
By continuity $D_\delta(\tau_k/r_k)\to R$. Since
$((2k)!)^{1/(2k)}\sim 2k/e$ and $\tau_k=O(k)$, the $2k$-th root
of the right hand side tends to $1/R$. An estimate with radius
$R'>R$ would bound the limit superior of the $2k$-th roots on the
left by $1/R'$, a contradiction.

\emph{Step 6. The limit as $\delta\uparrow1$.}
We first compute the behaviour of $D_1(v)$ as $v\to\infty$. For
$0\le\gamma<1/3$, \eqref{eq:phase-tail} gives
\[
 v^3\Psi(vx^\gamma)\longrightarrow \tfrac18 x^{-3\gamma},
 \qquad 0<v^3\Psi(vx^\gamma)\le C x^{-3\gamma}
 \quad (0<x\le a).
\]
Dominated convergence yields $v^3D_1(v)\to a^{1-3\gamma}/(8(1-3\gamma))$.
For $\gamma\ge1/3$ the substitution $y=v^{1/\gamma}x$ gives
\[
 D_1(v)=v^{-1/\gamma}\int_0^{av^{1/\gamma}}\Psi(y^\gamma)\,dy .
\]
For $\gamma>1/3$ the integral tends to the one in
\eqref{eq:radius-constant}. At $\gamma=1/3$ the integrand is
asymptotic to $1/(8y)$. Comparison on the tail gives
$D_1(v)\sim v^{-3}\log(av^3)/8\sim(3/8)v^{-3}\log v$.

Put $\epsilon=1-\delta$. For $0<\epsilon<1$ define the scale
$L_\epsilon$, the power $m_\gamma$ and the coefficient $A_\gamma$ by
\[
 (L_\epsilon,m_\gamma,A_\gamma)=
 \begin{cases}
 \big(\epsilon^{-1/4},\,3,\,a^{1-3\gamma}/(8(1-3\gamma))\big),
          &0\le\gamma<1/3,\\[2pt]
 \big((\epsilon^{-1}\log(1/\epsilon))^{1/4},\,3,\,3/32\big),
          &\gamma=1/3,\\[2pt]
 \displaystyle\left(\epsilon^{-\gamma/(1+\gamma)},\,
      1/\gamma,\,\int_0^\infty\Psi(y^\gamma)\,dy\right),
          &\gamma>1/3 .
 \end{cases}
\]
As $\epsilon\downarrow0$ these asymptotics give
\begin{equation}\label{eq:scaled-phase}
 \frac{D_1(L_\epsilon w)}{\epsilon L_\epsilon}
 \longrightarrow A_\gamma w^{-m_\gamma}
 \quad\text{locally uniformly for }w>0 .
\end{equation}
Indeed, $L_\epsilon w$ tends uniformly to infinity on each compact
subinterval of $(0,\infty)$. At $\gamma=1/3$ we also use
\[
 \frac{\log(L_\epsilon w)}{\epsilon L_\epsilon^4}
 =\frac{\log(1/\epsilon)+\log\log(1/\epsilon)+4\log w}
        {4\log(1/\epsilon)}
 \longrightarrow\frac14
\]
uniformly on such subintervals.

By \eqref{eq:time-radius},
\[
 \frac{R_\gamma(1-\epsilon)}{\epsilon L_\epsilon}
 =\min_{w\ge0}\left(\rho_\gamma w+
        \frac{D_1(L_\epsilon w)}{\epsilon L_\epsilon}\right).
\]
The value at $w=1$ tends to $\rho_\gamma+A_\gamma$. Choose $0<w_-<1<w_+$
such that both $A_\gamma w_-^{-m_\gamma}$ and $\rho_\gamma w_+$ exceed $\rho_\gamma+A_\gamma+1$.
For sufficiently small $\epsilon$, monotonicity of $D_1$ and
\eqref{eq:scaled-phase} at $w=w_-$ exclude $w\le w_-$ from the minimum,
and the linear term excludes $w\ge w_+$. The same bounds hold for the
limiting function. Uniform convergence on $[w_-,w_+]$ therefore gives
\[
 \lim_{\epsilon\downarrow0}
 \frac{R_\gamma(1-\epsilon)}{\epsilon L_\epsilon}
 =\min_{w>0}(\rho_\gamma w+A_\gamma w^{-m_\gamma})
 =(m_\gamma+1)A_\gamma^{1/(m_\gamma+1)}(\rho_\gamma/m_\gamma)^{m_\gamma/(m_\gamma+1)} .
\]
The minimum occurs at $w=(m_\gamma A_\gamma/\rho_\gamma)^{1/(m_\gamma+1)}$.
Substituting $\rho_\gamma=a^{1+\gamma}/(1+\gamma)$ gives
$a\kappa_\gamma$ in all three cases. In particular, at $\gamma=1/3$
the fourth power of the limit is
$4^4(3/32)(\rho_\gamma/3)^3=3a^4/8$.
This proves \eqref{eq:radius-asymptotics}.
A positive radius at $\delta=1$ would also work for every $\delta<1$,
contrary to Step~5 and $R_\gamma(\delta)\to0$.
\end{proof}

\subsection{Proof of Theorem \ref{thm:profiles}}\label{subsec:proof-profiles}

\begin{proof}
Fix $\gamma\ge0$. For $\tau\ge\pi$ and $r\ge0$ set
\begin{equation}\label{eq:profile-phase}
 \Delta_\tau(r)=\operatorname{Re}\Lambda_\gamma(ir,\tau)-\tau\rho_\gamma
 =\int_0^a\big(\operatorname{Re}\sqrt{\tau^2x^{2\gamma}+ir}
             -\tau x^\gamma\big)\,dx .
\end{equation}

\emph{Step 1. The time frequency scale.}
Let $D_1$ be the decreasing function in Step 1 of the proof of
Theorem~\ref{thm:geom}. Factoring out $\sqrt r$ in
\eqref{eq:profile-phase} gives
\begin{equation}\label{eq:profile-phase-bounds}
 \Delta_\tau(r)=\sqrt r\,D_1(\tau/\sqrt r),\qquad r>0 .
\end{equation}
Thus $\Delta_\tau(\lambda r)\ge\sqrt\lambda\,\Delta_\tau(r)$ for
$\lambda\ge1$, and $\Delta_\tau$ is nondecreasing.

Define the frequency scale
\begin{equation}\label{eq:profile-band}
 B_\tau=\frac{P_\gamma(0,\tau)^2}{M_\gamma(\tau)}
 =\begin{cases}
    \tau^{3/2}, & 0\le\gamma<1/3,\\
    \tau^{3/2}/\sqrt{\log\tau}, & \gamma=1/3,\\
    \tau^{2/(1+\gamma)}, & \gamma>1/3 .
  \end{cases}
\end{equation}
With $\epsilon=1/\tau$, the scale in Step 6 of the proof of
Theorem~\ref{thm:geom} satisfies $L_{1/\tau}=\tau/\sqrt{B_\tau}$.
Hence \eqref{eq:profile-phase-bounds} and \eqref{eq:scaled-phase}
at $w=1$ yield
\[
 \Delta_\tau(B_\tau)
 =\frac{D_1(L_{1/\tau})}{\tau^{-1}L_{1/\tau}}
 \longrightarrow A_\gamma>0\qquad(\tau\to\infty),
\]
where $A_\gamma$ is the coefficient in \eqref{eq:scaled-phase}.
Continuity and positivity give $\Delta_\tau(B_\tau)\asymp1$
for all $\tau\ge\pi$.

\emph{Step 2. Necessity.}
Since $B_\tau\le\tau^{2/(1+\gamma)}\le\tau^2$, we have
$P_\gamma(r,\tau)\asymp P_\gamma(0,\tau)$ for $0\le r\le B_\tau$.
On this interval $\Delta_\tau(r)\le C$, while for $r\ge B_\tau$
Step 1 gives $\Delta_\tau(r)\ge c\sqrt{r/B_\tau}$. By
Lemma \ref{lem:green},
\begin{equation}\label{eq:profile-integral}
 \int_\R\mathcal N(\xi,\tau)^{-2}\,d\xi
 \asymp \frac{B_\tau e^{-2\tau\rho_\gamma}}{P_\gamma(0,\tau)^2}
 =\frac{e^{-2\tau\rho_\gamma}}{M_\gamma(\tau)} .
\end{equation}
Indeed the lower bound follows by integrating over $|\xi|\le B_\tau$.
For the upper bound use $P_\gamma(|\xi|,\tau)\ge P_\gamma(0,\tau)$
and $\int_{B_\tau}^\infty e^{-2c\sqrt{r/B_\tau}}\,dr
=2B_\tau\int_1^\infty v e^{-2cv}\,dv$.

Extend a finite-horizon output to the half line by
Theorem~\ref{thm:char} $(3)$. For $\tau=n\pi$, Fourier inversion,
Cauchy--Schwarz and \eqref{eq:profile-integral} give
\[
 M_\gamma(\tau)e^{2\tau\rho_\gamma}|h_n(t_0)|^2
 \le C\int_\R |\mathcal Fh_n(\xi)|^2\mathcal N(\xi,\tau)^2\,d\xi .
\]
Summation and Theorem \ref{thm:char} prove \eqref{eq:profile-class}.

\emph{Step 3. A time cutoff.}
Use the smooth zero extension of $\psi$ constructed in Step 4 of
the proof of Theorem~\ref{thm:geom}. This function cannot vanish on
any interval $(0,\varepsilon)$ with $\varepsilon>0$. Otherwise, for
every real $\sigma>0$ we would have
\[
 e^{-4\sqrt{\sigma}}=|\widehat\psi(\sigma)|
 \le\|\psi\|_{L^2(0,\infty)}e^{-\sigma\varepsilon}/\sqrt{2\sigma},
\]
which is impossible as $\sigma\to\infty$. We may therefore choose
$d>0$ with $\psi(d)\ne0$ and $[t_0-d,t_0+d]\subset I$. Set
\[
 \varphi(t)=\frac{\psi(d+t-t_0)\psi(d-t+t_0)}{\psi(d)^2}.
\]
Then $\varphi(t_0)=1$ and $\varphi$ is supported in $[t_0-d,t_0+d]$.
With the same Fourier convention on the whole real line, we have
\begin{equation}\label{eq:profile-cutoff}
 |\mathcal F\varphi(\eta)|\le C_d e^{-\sqrt2\sqrt{|\eta|}} .
\end{equation}
Indeed each factor in the numerator has Fourier transform of modulus
$e^{-2\sqrt2\sqrt{|\eta|}}$. In the convolution formula use
$\sqrt{|\eta|}\le\sqrt{|\eta-v|}+\sqrt{|v|}$ to extract
$e^{-\sqrt2\sqrt{|\eta|}}$, leaving an integral bounded by
$\int_\R e^{-\sqrt2\sqrt{|v|}}\,dv$.

\emph{Step 4. Sufficiency.}
Assume \eqref{eq:profile-class}. For each $n\ge1$ put $\tau=n\pi$
and prescribe the coefficient
\[
 h_n(t)=\frac{g_n\varphi(t)}{2B_\tau}
         \int_{-B_\tau}^{B_\tau}e^{ir(t-t_0)}\,dr .
\]
The normalised integral is real, bounded in modulus by one and equal to
one at $t_0$. Since $\varphi$ is bounded, the coefficient estimate
$|h_n(t)|\le\|\varphi\|_{L^\infty(\R)}\,|g_n|$ holds uniformly in
$t\in\R$. Hence Parseval's identity shows that the series
$h(t,\cdot)=\sum_{n\ge1}h_n(t)e_n$ converges uniformly in time in $L^2(0,1)$. It defines a continuous $L^2(0,1)$-valued function with
compact support in $I$ and $h(t_0,\cdot)=g$.

For $|r|\le B_\tau$ and $\eta=\xi-r$, \eqref{eq:prefactor} and
\eqref{eq:geom-upper} imply
\[
 \begin{aligned}
 P_\gamma(|\xi|,\tau)&\le C P_\gamma(0,\tau)(1+|\eta|)^{3/4},\
 W_\gamma(\xi,\tau)\le C e^{\tau\rho_\gamma+a\sqrt{|\eta|}} .
 \end{aligned}
\]
Here we used $B_\tau\le\tau^{2/(1+\gamma)}\le\tau^2$ and
$\Delta_\tau(|r|)\le C$. Define
\[
 K_I(\eta)=(1+|\eta|)^{3/4}e^{a\sqrt{|\eta|}}
             |\mathcal F\varphi(\eta)|.
\]
Since $a<1$, \eqref{eq:profile-cutoff} gives $K_I\in L^1(\R)$.
Fourier transformation gives
\[
 \mathcal F h_n(\xi)=\frac{g_n}{2B_\tau}
 \int_{-B_\tau}^{B_\tau}e^{-irt_0}\mathcal F\varphi(\xi-r)\,dr .
\]
The $L^2(\R)$ norm of $\int_{-B_\tau}^{B_\tau}K_I(\cdot-r)\,dr$
is at most $\sqrt{2B_\tau}\,\|K_I\|_{L^1(\R)}$ by Young's inequality.
Consequently, with a constant independent of $n$,
\[
 \begin{aligned}
 \int_\R|\mathcal F h_n(\xi)|^2P_\gamma(|\xi|,\tau)^2
      W_\gamma(\xi,\tau)^2\,d\xi
 &\le C_I |g_n|^2 e^{2\tau\rho_\gamma}
           \frac{P_\gamma(0,\tau)^2}{B_\tau}=C_I M_\gamma(\tau)e^{2\tau\rho_\gamma}|g_n|^2 .
 \end{aligned}
\]
Summing and using \eqref{eq:explicit-class} gives
$h\in\T_\gamma(\infty)$. Its smooth representative agrees with the
constructed function at every time by continuity in $L^2(0,1)$.
For $T<\infty$ restrict the output to $(0,T)$.

\emph{Step 5. Sharpness of the weight for $0\le\gamma\le1/3$.}
For $0\le\gamma\le1/3$ the ratio of $M_\gamma(\tau)$ to
$\tau^{2-1/(1+\gamma)}$ is
$\tau^{(1-3\gamma)/(2(1+\gamma))}$ for $\gamma<1/3$ and
$\sqrt{\log\tau}$ for $\gamma=1/3$. For $\tau=n\pi$ take
\[
 g_n=e^{-\tau\rho_\gamma}
       \tau^{-(3-1/(1+\gamma))/2}(\log\tau)^{-3/4}.
\]
These coefficients define a function in $L^2(0,1)$.
With the smaller weight the summands are $1/(\tau(\log\tau)^{3/2})$
and the series converges. In \eqref{eq:profile-class} the summands
are $1/(\tau\log\tau)$ at $\gamma=1/3$ and are eventually larger
than $1/(\tau\log\tau)$ for $\gamma<1/3$. Thus the series diverges.
\end{proof}

\subsection{Proof of Corollary \ref{cor:strict-inclusion}}\label{subsec:proof-inclusion}

\phantomsection\label{rem:gamma-limits}The optimal half-width in
Theorem~\ref{thm:geom} $(2)$ decreases strictly with $\gamma$ since
\[
\partial_\gamma\rho_\gamma
=\rho_\gamma\Big(\log a-\frac{1}{\gamma+1}\Big)<0.
\]
In particular $\rho_0=a$, $\rho_1=a^2/2$ and $\rho_\gamma\to0$ as
$\gamma\to\infty$. Taking $\xi=0$ and $\tau=\pi$ in Lemma~\ref{lem:expansion}
and dividing by $\pi$ gives, as $\gamma\downarrow0$,
\[
\rho_\gamma=a+\gamma a(\log a-1)+O(\gamma^2).
\]

\begin{proof}
For $\tau\ge\pi$, $P_\gamma(|\xi|,\tau)$ is nonincreasing in $\gamma$.
For $v\ge0$ the identity
\[
 \big(\operatorname{Re}\sqrt{i\xi+v}\big)^2
 =\tfrac12\big(\sqrt{\xi^2+v^2}+v\big)
\]
shows that the real part is nondecreasing in $v$. Since $x<1$ on
$(0,a)$, $W_\gamma(\xi,\tau)$ is also nonincreasing in $\gamma$.
The inclusion on the half line follows from \eqref{eq:explicit-class}.
Theorem~\ref{thm:char} $(3)$ gives the inclusion for finite $T$.

Fix $t_0\in I\subset(0,T)$ with $I$ an open interval. Let $g\in L^2(0,1)$
have sine coefficients $g_n=e^{-n\pi\rho_{\gamma_1}}$. Its sine series
converges locally uniformly in $|\operatorname{Im}\zeta|<\rho_{\gamma_1}$
by geometric comparison. Yet at $\gamma=\gamma_1$
the summands in \eqref{eq:profile-class} are $M_{\gamma_1}(n\pi)$
and tend to infinity. At $\gamma=\gamma_2$ they are
\[
 M_{\gamma_2}(n\pi)e^{-2n\pi(\rho_{\gamma_1}-\rho_{\gamma_2})}
\]
and are summable by \eqref{eq:profile-weight} since
$\rho_{\gamma_1}>\rho_{\gamma_2}$. By Theorem~\ref{thm:profiles}
some $h\in\T_{\gamma_2}(T)$ has compact time support in $I$ and
$h(t_0,\cdot)=g$, whereas no output in $\T_{\gamma_1}(T)$ takes
this value at $t_0$.
\end{proof}

\subsection{Proof of Corollary \ref{cor:time}}\label{subsec:proof-time}

\begin{proof}
Suppose $T>a^2/2$. Choose $d\in(a,b)$ with $d^2/2<T$. Under the
change of variables $z=\pi y$ the transverse interval becomes $(0,\pi)$
and the coefficient of $-\partial_z^2$ is $q(x)^2$ with $q(x)=\pi x$.
The vertical path $r\mapsto(d,\pi r)$, $0\le r\le1$, meets the hypotheses
of \cite[Theorem A.1]{DKR}. Its time threshold is
\[
 \frac1{q'(0)}\int_0^d q(x)\,dx=\frac{d^2}{2}.
\]
Changing back to $y$ preserves square integrability and the zero final
state. This proves null controllability for $T>a^2/2$.

For $0<T\le a^2/2$, \cite[Theorem 1.3(ii)]{BMM} excludes null
controllability even on the larger set
$\big((-b,-a)\cup(a,b)\big)\times(0,1)$. A control on $\omega$ could
be extended by zero to that set. Thus the single strip also fails to
give null controllability at these times. The minimal null control
time is therefore
\[
 \rho_1=\Phi_1(a)=\int_0^a r\,dr=\frac{a^2}{2}.
\]
Theorem \ref{thm:geom} $(2)$ gives extension to
$|\operatorname{Im}\zeta|<\rho_1$ for each output. Its example excludes
every larger strip on a set of times of positive measure. The supremum
in the statement is therefore $\rho_1$.
\end{proof}

\appendix

\section{Proofs of technical lemmas}\label{app:proofs}
This appendix contains the proofs of the technical lemmas stated in Section
\ref{sec:aux}.

\subsection{Proof of Lemma \ref{lem:square}}\label{app:square}

\begin{proof}
For real $s$ the assertion follows from reality of $F_s$. By
conjugation it remains to treat $\lambda=\operatorname{Im}s>0$.
For $a\le x<1$ integration by parts gives
\begin{equation}\label{eq:square-energy}
 -F_s'(x)\overline{F_s(x)}
 =\int_x^1\left(|F_s'(z)|^2+
              (s+\tau^2z^{2\gamma})|F_s(z)|^2\right)\,dz .
\end{equation}
The real part is strictly positive since $F_s'(1)=1$. Hence $F_s$
has no zero on $[a,1)$. Write $F_s=m e^{i\vartheta}$ there, where
$m=|F_s|$ and $\vartheta$ is a smooth argument. Define
\[
 B(x)=\int_x^1m(z)^2\,dz,\qquad
 p_0(x)=-\frac{m'(x)}{m(x)},\qquad q_0(x)=-\vartheta'(x).
\]
The real and imaginary parts of \eqref{eq:square-energy} imply
$p_0>0$ and $q_0=\lambda B/m^2>0$.

Set $d_0=m^2/B$ and $Z=4p_0-d_0-\sqrt2\,q_0$. The equation for
$F_s$ and the identity $B'=-m^2$ give
\[
 p_0'=p_0^2-q_0^2-\operatorname{Re}s-\tau^2x^{2\gamma},\qquad
 d_0'=d_0(d_0-2p_0),\qquad q_0'=q_0(2p_0-d_0).
\]
As $x\uparrow1$, the terminal data give $m(x)\sim1-x$ and
$m'(x)=\operatorname{Re}(F_s'(x)\overline{F_s(x)})/m(x)\to-1$.
Hence $B(x)\sim(1-x)^3/3$ and
\[
 p_0(x)\sim\frac1{1-x},\qquad d_0(x)\sim\frac3{1-x},\qquad
 q_0(x)\sim\frac{\lambda(1-x)}3 .
\]
Thus $Z(x)\sim1/(1-x)>0$ near $1$. At any zero of $Z$, substituting
$4p_0=d_0+\sqrt2\,q_0$ into its derivative yields
\[
 Z'=-4(\operatorname{Re}s+\tau^2x^{2\gamma})
       -\frac14(d_0-3\sqrt2\,q_0)^2<0 .
\]
If $Z$ had a zero in $[a,1)$, it would have a last one, since $Z$
is positive near $1$. The derivative there would be nonnegative,
a contradiction. Thus $Z>0$ on $[a,1)$.

On $[a,b]$ put $M=m^2/q_0$. Since
\[
 -\frac{M'}M=4p_0-d_0\ge\sqrt2\,q_0,
\]
the function $L=-M'-\sqrt2\,m^2$ is nonnegative. Differentiation gives
\[
 (M e^{2i\vartheta})'=-(\sqrt2+2i)F_s^2-L e^{2i\vartheta}.
\]
Integrating and using the reverse triangle inequality gives
\[
 \sqrt6\left|\int_a^b F_s(x)^2\,dx\right|
 \ge M(a)-M(b)-\int_a^b L(x)\,dx
 =\sqrt2\int_a^b |F_s(x)|^2\,dx .
\]
This proves \eqref{eq:square-bound}.
\end{proof}

\subsection{Proof of Lemma \ref{lem:green}}\label{app:green}

\begin{proof}
Fix $\tau\ge\pi$ and $s\in\overline{\mathbb C_+}$. On $[0,1]$ write
$Q(x)=s+\tau^2x^{2\gamma}$, $p(x)=\sqrt{Q(x)}$ and
$\theta(x)=\int_0^x p(r)\,dr$. Put $K=(\tau^2+|s|)^{1/2}$.

\emph{Step 1. Representation.}
Let $U_s''=QU_s$ with $U_s(0)=1$ and $U_s'(0)=0$, and use the
right endpoint solution $F_s$ of Lemma \ref{lem:square}.
Both solutions and their first derivatives depend holomorphically
on $s$. Indeed, successive integrations of the first order system
give a series whose $j$-th term on a compact parameter set is bounded
by $C^j/j!$ for a constant $C$ on that set.
The even extension of $U_s$ cannot vanish at $1$, since otherwise
$-s$ would be a Dirichlet eigenvalue of the positive operator
$\Lop_\tau$. The constant Wronskian $U_sF_s'-U_s'F_s$ has values
$F_s'(0)$ and $U_s(1)$ at the endpoints. By reflection, the solution
with a unit point source at zero is $-F_s(|x|)/(2U_s(1))$, whose
derivative has jump $-1$. Integration by parts without conjugation
gives symmetry of the Green kernel in its spatial variables. Thus
\begin{equation}\label{eq:green-rep}
 \mathcal G_{s,\tau}(0,x)=-\frac{F_s(x)}{2U_s(1)},\qquad 0<x<1 ,
\end{equation}
and
\begin{equation}\label{eq:green-N}
 \|\mathcal G_{s,\tau}(0,\cdot)\|_{L^2(a,b)}^{-1}
 =\frac{2|U_s(1)|}{\|F_s\|_{L^2(a,b)}} .
\end{equation}

\emph{Step 2. A comparison along either direction.}
Use the pairs
\[
 (w(t),P(t))=(U_s(t),p(t))
 \quad\text{or}\quad
 (w(t),P(t))=(-F_s(1-t),p(1-t)).
\]
In both cases $w''=P^2w$ and $w'(0)\overline{w(0)}=0$. Hence
\begin{equation}\label{eq:green-energy}
 w'(t)\overline{w(t)}
 =\int_0^t\big(|w'(r)|^2+P(r)^2|w(r)|^2\big)\,dr .
\end{equation}
In particular $|w|$ is nondecreasing. The real part on the right is
nonnegative and the imaginary part has the sign of $\operatorname{Im}s$
or is zero. Wherever $P\ne0$ this implies
$\operatorname{Re}((w'/P)\overline w)\ge0$. Put $A=w+w'/P$.
Wherever $P$ is differentiable and nonzero,
\[
 |A|\ge\max\{|w|,|w'/P|\},\qquad
 A'=PA-\frac{P'}{P}\frac{w'}{P}.
\]
By uniqueness $A$ never vanishes there. On any interval where $P$ is
smooth and nonzero,
\begin{equation}\label{eq:green-theta}
 \left|\frac{d}{dt}\log|A|-\operatorname{Re}P\right|
 \le\frac{|P'|}{|P|}.
\end{equation}
Write $Y=\operatorname{Re}(P^2)$ and $\beta=|\operatorname{Im}s|$.
Since $Y$ is monotone and $|P|^2=\sqrt{Y^2+\beta^2}$, on such an
interval $[t_1,t_2]$ we have
\[
 \int_{t_1}^{t_2}\frac{|P'|}{|P|}\,dt
 =\frac12\left|\left[\log\big(Y+\sqrt{Y^2+\beta^2}\big)
              \right]_{t_1}^{t_2}\right|
 \le\left|\log\frac{|P(t_2)|}{|P(t_1)|}\right|+\frac{\log2}{2}.
\]
Here $|P|^2\le Y+\sqrt{Y^2+\beta^2}\le2|P|^2$.

We will compare $A$ with $w$ at points satisfying $t\ge1-b$ and
$|P(t)|\ge cK$. Put $\ell=(1-b)/K$. Since $|w''(r)|\le K^2|w(t)|$
for $t-\ell\le r\le t$, Taylor's formula at $t$ gives
\[
 \ell|w'(t)|\le(2+\ell^2K^2/2)|w(t)|.
\]
Thus $|A(t)|\asymp |w(t)|$ at these points.

\emph{Step 3. The two solutions.}
For the reversed solution $w(t)=-F_s(1-t)$, on $0\le t\le1-a$ we have
$|P(t)|\asymp K$ and $\operatorname{Re}P(t)\ge |P(t)|/\sqrt2$.
Indeed $|s+v|\ge(|s|+v)/\sqrt2$ for $v\ge0$. Since
$|A(0)|=1/|p(1)|\asymp K^{-1}$, integrating
\eqref{eq:green-theta} gives
\[
 |F_s(x)|\asymp K^{-1}
 \exp\big(\operatorname{Re}(\theta(1)-\theta(x))\big),
 \qquad a\le x\le b .
\]
On $[a,b]$, $\operatorname{Re}p\asymp K$, so integration of the
squared estimate uses
$\int_0^{b-a}e^{-cKt}\,dt\asymp K^{-1}$ for the fixed comparison constants $c>0$. Hence
\begin{equation}\label{eq:green-F}
 \|F_s\|_{L^2(a,b)}\asymp
 K^{-3/2}\exp\big(\operatorname{Re}(\theta(1)-\theta(a))\big).
\end{equation}

For $w=U_s$, let $d\in(0,1)$ be the unique point with $d|p(d)|=1$.
Such a point exists because $x|p(x)|$ increases strictly from zero to
a value at least $\tau$. On $[0,d]$ we have $|p|\le1/d$. After scaling
$x=dt$, the function $V_d(t)=U_s(dt)$ satisfies
$|V_d''|\le |V_d|$ on $[0,1]$, with initial data $(1,0)$.
The integral equations for $V_d,V_d'$ and Gronwall's inequality give
$|V_d(t)|+|V_d'(t)|\le e^t$. Since $|U_s(d)|\ge1$ by
\eqref{eq:green-energy}, we have $1\le |A(d)|\le e$ and $|\theta(d)|\le1$.
Since $d^{-2}=|s+\tau^2d^{2\gamma}|$ is at least both $|s|$ and
$\tau^2d^{2\gamma}$, we have $d\le\tau^{-1/(1+\gamma)}$ and
\begin{equation}\label{eq:green-scale}
 \tfrac12\big(|s|+\tau^{2/(1+\gamma)}\big)
 \le d^{-2}\le |s|+\tau^2d^{2\gamma}
 \le |s|+\tau^{2/(1+\gamma)} .
\end{equation}

On $[d,1]$ set
\[
 Z_s=\frac{U_s-U_s'/p}{A},\qquad A=U_s+U_s'/p.
\]
The sign of $\operatorname{Re}((U_s'/p)\overline{U_s})$ established
in Step 2 gives $|Z_s|\le1$. Differentiation using $U_s''=p^2U_s$
yields
\begin{equation}\label{eq:green-ratio}
 \frac{A'}{A}=p-\frac{p'}{2p}+\frac{p'}{2p}Z_s,\qquad
 Z_s'=-2pZ_s+\frac{p'}{2p}(1-Z_s^2).
\end{equation}
Substituting the second identity into the last term of the first
and integrating by parts gives
\[
 \int_d^1\frac{p'}{2p}Z_s\,dx
 =-\left[\frac{p'}{4p^2} Z_s\right]_d^1
 +\int_d^1\left(\frac{p'}{4p^2}\right)'Z_s\,dx
 +\int_d^1\frac{(p')^2}{8p^3}(1-Z_s^2)\,dx .
\]
Indeed $p'=\gamma\tau^2x^{2\gamma-1}/p$ and
$|p|^2\ge\tau^2x^{2\gamma}$ give
\[
 \left|\frac{p'}p\right|\le\frac{\gamma}{x},\qquad
 \left|\left(\frac{p'}{p^2}\right)'\right|
 \le\frac{\gamma(|2\gamma-1|+3\gamma)}{x^2|p|}.
\]
As $|p(x)|\ge1/d$ on $[d,1]$, the boundary term is bounded and the
two integrals are bounded in modulus by a constant times
$\int_d^1d\,x^{-2}\,dx=1-d$. Taking real parts and integrating
the first identity in \eqref{eq:green-ratio} therefore yields
\[
 \left|\log\frac{|A(1)|}{|A(d)|}
 -\operatorname{Re}(\theta(1)-\theta(d))
 +\frac12\log\frac{|p(1)|}{|p(d)|}\right|\le C .
\]
Using $|p(1)|\asymp K$, $|p(d)|=1/d$, the bounds at $d$ and
$|A(1)|\asymp|U_s(1)|$, we obtain
\begin{equation}\label{eq:green-u}
 |U_s(1)|\asymp (dK)^{-1/2}e^{\operatorname{Re}\theta(1)} .
\end{equation}
Combining \eqref{eq:green-N}, \eqref{eq:green-F} and \eqref{eq:green-u}
gives $K d^{-1/2}e^{\operatorname{Re}\theta(a)}$ up to constant factors.
Now \eqref{eq:green-scale} and $\theta(a)=\Lambda_\gamma(s,\tau)$ give
\eqref{eq:green-bounds}. For $s=i\xi$ the stated inequalities follow
from $K\le P_\gamma(|\xi|,\tau)\le K^{3/2}\le(1+\tau+|\xi|)^2$.
\end{proof}

\subsection{Proof of Lemma \ref{lem:range}}\label{app:range}

\begin{proof}
Fix $\gamma\ge0$ and $\tau\ge\pi$.

\emph{Step 1.} Let $u$, $f$ and $h_u$ be as in the lemma.
The one-dimensional estimate of Lemma \ref{lem:modes}, first on
$(0,T)$ and then by monotone convergence and the Dirichlet
Poincar\'e inequality, gives
\[
 \sup_{t\ge0}\|f(t)\|_{L^2(-1,1)}^2+
 \int_0^\infty\|f(t)\|_{H^1_0(-1,1)}^2\,dt
 \le C\|u\|^2_{L^2((0,\infty)\times(a,b))}.
\]
By \eqref{eq:trace-one-dim}, $h_u\in L^2(0,\infty)$. For
$s\in\mathbb C_+$ the Laplace integral of $f$ converges in
$H^1_0(-1,1)$, so evaluation at zero commutes with it. Test the modal
equation with $\overline\psi$, $\psi\in H^1_0(-1,1)$, multiply by
$e^{-st}$ and integrate by parts in time. The endpoint terms vanish
by the zero initial condition and the uniform $L^2$ bound on $f$.
For the spatial function $\widehat f(s)$ this gives
\[
 \int_{-1}^1\Big(\partial_x\widehat f(s)\,\overline{\psi'}
 +(s+\tau^2|x|^{2\gamma})\widehat f(s)\overline\psi\Big)\,dx
 =\int_a^b\widehat u(s,x)\overline{\psi(x)}\,dx .
\]
The distributional second derivative of $\widehat f(s)$ is in $L^2(-1,1)$,
so $\widehat f(s)\in D(\Lop_\tau)$. Consequently
$\widehat f(s)=(\Lop_\tau+s)^{-1}\1_{(a,b)}\widehat u(s)$.
Evaluating at zero proves \eqref{eq:range-laplace}.

By \eqref{eq:green-rep} the kernel depends continuously on $s$ in
the closed right half-plane with values in $L^2(a,b)$. On each
compact frequency interval, $\mathcal G_{\sigma+i\xi,\tau}(0,\cdot)$
therefore converges uniformly in that space as $\sigma\downarrow0$.
The transforms of $u$ and $h_u$ converge in $L^2$ to their boundary
values. Cauchy--Schwarz in $x$ thus gives convergence of the right
hand side of \eqref{eq:range-laplace} in $L^2$ on the interval.
Taking the intervals $[-j,j]$, $j\ge1$, proves the boundary identity
almost everywhere on $\R$.

\emph{Step 2.} Assume (i) and choose any $u$ with $h_u=h$.
By \eqref{eq:range-laplace}, for almost every $\xi$ we have
\[
 |\mathcal F h(\xi)|^2
 \le\|\mathcal G_{i\xi,\tau}(0,\cdot)\|^2_{L^2(a,b)}
    \|\widehat u(i\xi,\cdot)\|^2_{L^2(a,b)} .
\]
The kernel norm is positive by Lemma \ref{lem:green}. Dividing by
$\|\mathcal G_{i\xi,\tau}(0,\cdot)\|^2_{L^2(a,b)}$ and integrating in
$\xi$ yields
\[
\int_\R|\mathcal F h(\xi)|^2\big\|\mathcal G_{i\xi,\tau}(0,\cdot)\big\|^{-2}_{L^2(a,b)}d\xi
\le\int_\R\|\widehat u(i\xi,\cdot)\|^2_{L^2(a,b)}d\xi
=2\pi\|u\|^2_{L^2((0,\infty)\times(a,b))},
\]
the last identity being the Plancherel theorem. This proves (i)$\Rightarrow$(ii).

By Lemma \ref{lem:green},
\[
 \mathcal N(\xi,\tau)\ge c(\tau^2+|\xi|)^{1/2}W_\gamma(\xi,\tau),
 \qquad \xi\in\mathbb R .
\]
Since $\operatorname{Re}(r+i\xi)^{1/2}\ge|\xi|^{1/2}/\sqrt2$ for every
$r\ge0$, one has
\[
\operatorname{Re}\Lambda_\gamma(i\xi,\tau)
\ge\frac a{\sqrt2}\,|\xi|^{1/2},\qquad \xi\in\mathbb R .
\]
Hence, for every $j\ge0$, there is a constant $C_j>0$, depending only on
$\gamma$, $a$, $b$ and $\tau$, such that
\[
|\xi|^{2j}\le C_j\|\mathcal G_{i\xi,\tau}(0,\cdot)\|^{-2},
\qquad \xi\in\mathbb R .
\]
The weighted condition in (ii) therefore implies
\[
\int_\R|\xi|^{2j}|\mathcal F h(\xi)|^2d\xi<\infty,\qquad j\ge0 .
\]
Hence the extension of $h$ by zero to $\mathbb R$ belongs to $H^j(\mathbb R)$
for every $j$, and therefore coincides almost everywhere with a function of
class $C^\infty$ on $\mathbb R$. Since this function vanishes on
$(-\infty,0)$, all its derivatives vanish at $t=0$, that is
$h\in C^\infty_{(0)}[0,\infty)$. This argument uses only the weighted
condition in (ii), so the smoothness conclusion holds under (ii) as well.

\emph{Step 3.} Assume (ii). For $s\in\overline{\mathbb C_+}$ put
$G_s(x)=\mathcal G_{s,\tau}(0,x)$ on $(a,b)$ and define the linear
functional $\nu(s)g=\int_a^bG_s(x)g(x)\,dx$ on the complex space
$L^2(a,b)$. Its norm is $\|G_s\|_{L^2(a,b)}$. By \eqref{eq:green-rep}
and \eqref{eq:square-bound},
\[
 \left|\int_a^bG_s(x)^2\,dx\right|
 \ge\frac1{\sqrt{3}}\|G_s\|_{L^2(a,b)}^2>0.
\]
Set
\begin{equation}\label{eq:range-J}
 J(s,x)=\frac{G_s(x)}{\displaystyle\int_a^b G_s(z)^2\,dz}.
\end{equation}
Both $\nu$ and $J$ are holomorphic in $\mathbb C_+$ and continuous
up to its boundary, since the integral of the square is a continuous
quadratic form without conjugation. We have $\nu(s)J(s)=1$.
The same bound gives
\[
 \|J(s)\|_{L^2(a,b)}\le\sqrt{3}\,\|\nu(s)\|^{-1}.
\]
Since $\operatorname{Re}\Lambda_\gamma(s,\tau)
\le a\sqrt{|s|}+\tau\rho_\gamma$, \eqref{eq:green-bounds} gives,
for this fixed $\tau$,
\[
 \|J(s)\|_{L^2(a,b)}\le C_\tau e^{C_\tau\sqrt{|s|}},
 \qquad \operatorname{Re}s\ge0 .
\]
We now set $\widehat u(s,x')=\widehat h(s)J(s,x')$. Then $\widehat u$ is
holomorphic on $\mathbb C_+$ with values in $L^2(a,b)$, and
\[
\int_\R|\mathcal F h(\xi)|^2\|\nu(i\xi)\|^{-2}\,d\xi
=\int_\R|\mathcal F h(\xi)|^2
\big\|\mathcal G_{i\xi,\tau}(0,\cdot)\big\|^{-2}_{L^2(a,b)}d\xi<\infty .
\]
Lemma \ref{lem:hardy} with $\mathcal B=L^2(a,b)$ and $\kappa=1/2$
gives $\widehat u\in H^2(\mathbb C_+;L^2(a,b))$. The Paley--Wiener
isomorphism \cite[Corollary 8.1.3]{STW} supplies
$u\in L^2((0,\infty)\times(a,b))$ with this Laplace transform.
By \eqref{eq:hardy-norm} and the boundary bound on $J$,
\[
 \|u\|^2_{L^2((0,\infty)\times(a,b))}
 =\frac1{2\pi}\int_\R|\mathcal Fh(\xi)|^2\|J(i\xi)\|_{L^2(a,b)}^2\,d\xi
 \le\frac{3}{2\pi}\int_\R|\mathcal Fh(\xi)|^2\mathcal N(\xi,\tau)^2\,d\xi .
\]
By \eqref{eq:range-laplace}, $\widehat h_u=\widehat h$ since
$\nu(s)J(s)=1$. Injectivity of the Laplace transform yields $h_u=h$.
For real $h$, taking the real part of $u$ preserves this output and
does not increase the norm. This proves (i) and the asserted estimate.
\end{proof}

\section*{Conflict of Interest}
 The authors declare no conflict of interest.

\section*{Data Availability}
 Data sharing is not applicable to this article, as no datasets were generated or analyzed during
the current study.


\bibliographystyle{siamplain}
\bibliography{ref}
\end{document}